\documentclass[10pt]{amsart}
\usepackage[a4paper,margin=1.00in]{geometry}
\usepackage{amsmath,amssymb,amsthm,mathtools}
\usepackage{xcolor}
\usepackage{enumitem}

\usepackage[colorlinks=true,urlcolor=blue,
citecolor=red,linkcolor=blue,linktocpage,pdfpagelabels,
bookmarksnumbered,bookmarksopen]{hyperref}

\usepackage{etoolbox}
\makeatletter
\patchcmd{\@settitle}
  {\uppercasenonmath\@title}
  {}{}{}
\patchcmd{\@setauthors}
  {\MakeUppercase{\authors}}
  {\authors}{}{}
\makeatother



\allowdisplaybreaks[2]
\numberwithin{equation}{section}
\newtheorem{theorem}{Theorem}[section]
\newtheorem{proposition}[theorem]{Proposition}
\newtheorem{lemma}[theorem]{Lemma}

\theoremstyle{definition}

\theoremstyle{remark}

\newcommand{\R}{\mathbb R}

\newcommand{\dd}{\,\mathrm d}

\newcommand{\E}{\mathcal E}

\title[Radial bound states with harmonic potential]{
Uniqueness of prescribed-node radial bound states for a nonlinear
Schr\"odinger equation with harmonic potential}
\author{Wenjing Chen and Zexi Wang\({}^{\dagger}\)}
\date{}
\address{School of Mathematics and Statistics, Southwest University,
Chongqing 400715, China}
\email{wjchen@swu.edu.cn}
\email{zxwangmath@163.com}
\thanks{\({}^{\dagger}\)Corresponding author. E-mail address:
zxwangmath@163.com.}
\thanks{This work was supported by the National Natural Science Foundation
of China (No. 12671143).}
\hypersetup{
 pdftitle={Uniqueness of prescribed-node radial bound states for a nonlinear Schrodinger equation with harmonic potential},
 pdfauthor={Wenjing Chen and Zexi Wang},
 pdfsubject={Prescribed-node uniqueness for a nonlinear harmonic oscillator},
 pdfkeywords={harmonic potential, radial bound states, prescribed-node uniqueness, shooting method}}
\begin{document}
\begin{abstract}
We establish the uniqueness of radial bound states with
a prescribed number of nodes for the nonlinear
Schr\"odinger equation with harmonic potential
\[
 -\Delta u+|x|^2u=|u|^{p-1}u\quad\text{in }\R^n,
 \qquad n\ge2,\quad 1<p<2^*-1,
\]
where $2^*=2n/(n-2)$ for $n\ge3$ and $2^*=\infty$ for $n=2$.
For every integer $k\ge1$, there is exactly one radial
bound state with $u(0)>0$ and exactly $k$ zeros
in $(0,\infty)$. The main difficulty lies in propagating sign information
for the shooting variation across successive nodes in
the presence of the harmonic potential.
To overcome this difficulty, we introduce a singular
change of variables and incorporate the resulting
inverse-square term into two positive Pohozaev functionals.
By combining these functionals with weighted comparisons
at equal absolute heights and a comparison at infinity,
we establish the uniqueness throughout the subcritical range.
\end{abstract}
\maketitle
\markboth{W. Chen and Z. Wang}{Radial bound states with harmonic potential}

\section{Introduction and main result}

We study the uniqueness of radial sign-changing solutions of
\begin{equation}\label{eq:PDE}
 -\Delta u+|x|^2u=|u|^{p-1}u\quad\text{in }\R^n,
 \qquad u(x)\to0\quad\text{as }|x|\to\infty,
\end{equation}
where $n\ge2$ and
\begin{equation}\label{range}
 1<p<p_c(n),\qquad
 p_c(n)=\frac{n+2}{n-2}\quad(n\ge3),\qquad p_c(2)=\infty.
\end{equation}
The energy space is
\[
 \Sigma=\{u\in H^1(\R^n):|x|u\in L^2(\R^n)\},
 \qquad \Sigma_{\rm rad}=\Sigma\cap H^1_{\rm rad}(\R^n).
\]
A nontrivial regular solution in $\Sigma_{\rm rad}$ tending
to zero at infinity is called a \emph{radial bound state}.
It is a \emph{$k$-node bound state} if its radial profile has exactly
$k$ zeros in $(0,\infty)$. We fix the sign by requiring $u(0)>0$.
Writing $r=|x|$, the associated shooting problem is
\begin{equation}\label{uode}
 u''+\frac{n-1}{r}u'-r^2u+|u|^{p-1}u=0,
 \qquad u(0)=\alpha>0,\quad u'(0)=0.
\end{equation}
Every positive-radius zero is simple by ODE uniqueness.

Equation~\eqref{eq:PDE} is the profile equation for zero-frequency
standing waves of the focusing nonlinear Schr\"odinger equation
with harmonic potential
\[
 i\partial_t\psi=-\Delta\psi+|x|^2\psi-|\psi|^{p-1}\psi.
\]
The harmonic potential $|x|^2$, which models the trapping
of Bose--Einstein condensates, breaks the spatial
translation invariance of the Schr\"odinger equation
\cite{Carles2002,TW98}.
Substituting the standing-wave ansatz $\psi(t,x)=e^{i\omega t}u(x)$
gives the profile equation
\[
 -\Delta u+(|x|^2+\omega)u=|u|^{p-1}u.
\]
At zero frequency, $\omega=0$, its decaying solutions
satisfy \eqref{eq:PDE}. The stability of standing waves has also been studied in \cite{F01,O18,RW88,Z00}.
Hirose and Ohta~\cite{HO2002,HO2007} established the uniqueness of
positive solutions for $\omega>-n$ in the subcritical range; see also \cite{SW13}.
Hadj Selem~\cite[Theorems~3.1 and~4.1]{Selem} established the
existence of radial bound states with exactly $k$ zeros for
$\omega>-(4k+n)$ in the subcritical range. In particular, the existence
at $\omega=0$ is known for every $k\ge1$. We ask whether the nodal
count determines such a bound state uniquely once its sign is fixed
by $u(0)>0$.

The corresponding prescribed-node problem has been extensively
studied for standing waves of the nonlinear Schr\"odinger equation
without a potential
\[
 -\Delta u=f(u)\quad\text{in }\R^n.
\]
For a power nonlinearity, normalization of a positive frequency
gives $f(u)=-u+|u|^{p-1}u$.
 The existence and multiplicity theory
of Berestycki and Lions~\cite{BL1983I,BL1983II}, together with the
shooting construction of McLeod, Troy and Weissler~\cite{MTW1990},
established a framework for studying radial bound states with
a prescribed number of zeros.
For positive solutions, fundamental
contributions include the uniqueness criterion of Peletier and
Serrin~\cite{PS1983}, Kwong's uniqueness theorem for the power
equation~\cite{Kwong1989}, and the quasilinear results of Serrin and
Tang~\cite{ST2000}. For sign-changing solutions, Troy~\cite{Troy2005} proved the 
 uniqueness of the one-node bound state in $\R^3$
for a specific piecewise linear nonlinearity.
Cort\'azar, Garc\'ia-Huidobro and Yarur obtained the 
uniqueness criteria for the one-node case~\cite{CGHY2009}
and subsequently for arbitrary prescribed nodal counts
in dimensions $2\le n\le4$~\cite{CGHY2011}.
 For the power equation in dimensions
$n\ge3$, Ao, Wei and Yao~\cite{AoWeiYao2016} proved, for each
fixed $k\ge1$, the uniqueness and nondegeneracy of radial $k$-node bound states for $p$ sufficiently close
to the critical exponent $(n+2)/(n-2)$ from below.
In the three-dimensional
cubic case, Cohen, Li and Schlag~\cite{CohenLiSchlag2024} gave a
computer-assisted proof of the uniqueness of radial $k$-node bound states
for $1\le k\le20$.
Tang~\cite{Tang} established prescribed-node uniqueness of radial bound states
throughout the subcritical range in
dimensions $n\ge3$. His proof studies the variation of the radial
solution with respect to its central value. A phase-transition
argument propagates the required sign information across
successive nodal phases, providing the shooting separation needed
to prove the uniqueness.

Recent work has extended this analysis to other nonlinearities
and geometric settings. Zhang and Zhang~\cite{ZZ} studied a
sublinear model and extended
Tang's uniqueness result for the superlinear power equation
to dimension two. Badalucco~\cite{Badalucco} investigated radial equations
on spherically symmetric manifolds. Beyond the pure-power case,
Liu, Sun and Zou~\cite{LiuSunZou2026} established prescribed-node uniqueness for the logarithmic Schr\"odinger
equation. For the equation $-\Delta u+u+\varepsilon|u|^{q-1}u=|u|^{p-1}u$,
Guo, Ji and Luo~\cite{GuoJiLuo2026} established
prescribed-node uniqueness for sufficiently small
$\varepsilon>0$.
In the case $1<q<p<p_c(n)$ and $n\ge3$,
Cheng and Wang~\cite{ChengWang2026} removed the smallness
restriction on $\varepsilon$ and further established radial
nondegeneracy.
For the corresponding zero-mass equation, we proved
prescribed-node uniqueness throughout the subcritical
range in dimensions $n\ge3$~\cite{CW2026}.
More recently, Jing and Liu~\cite{JL26} developed
a shooting method based on energy coordinates and
established a general uniqueness criterion for radial
bound states with a prescribed number of nodes in
dimensions $n\ge2$, thereby resolving Tang's
double-power uniqueness conjectures.
At critical exponential growth in dimension two,
Majdoub~\cite{Majdoub2026} identified obstructions to the
power-type uniqueness criteria and established a shooting pairing
principle, while the nonuniqueness of nodal bound states
remains conjectural.

The general uniqueness theory developed by Jing and
Liu~\cite{JL26} applies to autonomous scalar field
equations. In \eqref{eq:PDE}, however, the harmonic
potential introduces an explicit dependence on the
radius, posing an additional difficulty in propagating
comparison estimates across successive nodes.
Our main result establishes prescribed-node uniqueness
throughout the full subcritical range.


\begin{theorem}\label{thm:main}
Assume $n\ge2$ and \eqref{range}. For every integer $k\ge1$,
equation \eqref{eq:PDE} has exactly one radial $k$-node bound state
with $u(0)>0$.
\end{theorem}

The existence assertion follows from Hadj Selem~\cite[Theorems~3.1 and~4.1]{Selem}. We therefore focus on the uniqueness.
Our proof builds on the shooting method of Tang~\cite{Tang}. A central difficulty in adapting this method to
\eqref{uode} is that the harmonic potential contributes
different amounts to the energy at points on opposite
sides of a node where $|u|$ takes the same value.
This explicit dependence on the radius prevents a direct
application of the comparison arguments developed for
autonomous equations.

In Section~\ref{sec:prelim}, we introduce the singular change
of variables
\[
 a=\frac{1}{p-1},\qquad t=\frac{r^2}{2},\qquad
 u(r)=r^{2a}w(t),
\]
which preserves the nodal count and transforms \eqref{uode} into
\[
 w''+\frac{D-1}{t}w'+|w|^{p-1}w-w
 +\frac{\gamma}{t^2}w=0,
\]
where
\[
 D=\frac{n+2}{2}+2a>2,\qquad
 \gamma=a\left(a+\frac{n-2}{2}\right)>0.
\]
The regular initial condition at the origin becomes
$w(t)\sim\alpha(2t)^{-a}$ as $t\to0^+$. The transformed equation remains nonautonomous because
of the inverse-square potential. Its homogeneity, however, allows us to recover several comparison identities from the autonomous case.
 In Section~\ref{sec:comparisons}, we construct two
positive Pohozaev functionals whose derivatives contain
no explicit dependence on $\gamma$.
Their positivity provides the monotonicity and
slope estimates needed for the subsequent comparisons.
In Section~\ref{firstproof}, we study the shooting variation
$v=\partial_\alpha w$. We show that, up to the first extremum
of $w$, the variation $v$ has exactly one zero, which precedes
the first zero of $w$. The same conclusion holds between
consecutive extrema, provided that three comparison
functionals are positive at the initial extremum.
The main difficulty is to recover these sign conditions at
the next extremum. The preceding comparison yields two of
them, whereas the third functional is singular at the
intervening node. To overcome this difficulty, we use an
auxiliary function that remains regular across the node
and agrees with the third functional at the next extremum.
In Section~\ref{sec:renewal-full}, we establish weighted
comparisons at equal absolute heights and lower bounds
for the logarithmic slope $-tw'/w$.
A key ingredient is a weighted energy identity that
controls the additional terms arising from the
inverse-square potential. Retaining the potential-energy
contribution in this identity yields a sharper slope
estimate for large planar exponents and completes the
induction throughout the subcritical range.
Finally, in Section~\ref{sec:tail}, we use a critical-radius
estimate and a comparison at infinity to show that the
number of zeros jumps from $k$ to $k+1$ as $\alpha$
increases through the central value of a $k$-node bound
state. A boundary argument for the shooting sets then
yields global uniqueness.

\section{Shooting preliminaries and the singular transformation}\label{sec:prelim}
Throughout the remainder of the paper, $n,p$ satisfy \eqref{range}.
We denote by $u(r,\alpha)$
the regular solution of \eqref{uode} and write $V=\partial_\alpha u$.
Unless otherwise stated, $u$ denotes a fixed radial
bound state with finitely many nodes.

\subsection{Shooting, energy estimates, and exponential decay}
Writing \eqref{uode} in divergence form, we obtain
\begin{equation}\label{eq:divergence}
 (r^{n-1}u')'
 =r^{n-1}\bigl(r^2u-|u|^{p-1}u\bigr).
\end{equation}
Integrating twice and using the initial conditions gives
\[
 u(r,\alpha)=\alpha-
 \int_0^r t^{1-n}\int_0^t s^{n-1}
 \bigl(|u(s,\alpha)|^{p-1}u(s,\alpha)-s^2u(s,\alpha)\bigr)
 \,\dd s\,\dd t.
\]
For $h\in C([0,R])$, define
\[
 (\mathcal Kh)(r)=
 \int_0^r t^{1-n}\int_0^t s^{n-1}h(s)\,\dd s\,\dd t.
\]
Then
\[
 \|\mathcal Kh\|_\infty\le\frac{R^2}{2n}\|h\|_\infty,
 \qquad
 \|(\mathcal Kh)'\|_\infty\le\frac{R}{n}\|h\|_\infty.
\]
Since $(r,s)\mapsto |s|^{p-1}s-r^2s$ is locally Lipschitz
in $s$, the contraction mapping theorem yields a unique regular
solution for sufficiently small $R$, uniformly for
$\alpha$ in any compact subset of $[0,\infty)$.
In particular, $\alpha=0$ gives only the trivial solution.
The nonlinearity is $C^1$ in $u$ for every $p>1$. Continuous dependence of $u$ on $\alpha$, together with
uniform continuity of the derivative of the nonlinearity
on bounded sets, implies
that the coefficients in the difference-quotient
equations converge uniformly to $p|u|^{p-1}-r^2$.
The same contraction estimate therefore gives convergence to
the unique solution
\[
 V(r)=1-\int_0^r t^{1-n}\int_0^t s^{n-1}
 \bigl(p|u(s)|^{p-1}-s^2\bigr)V(s)\,\dd s\,\dd t.
\]
The derivative estimate above also gives convergence in
$C^1([0,R])$. Thus $V=\partial_\alpha u$, with
$V(0)=1$ and $V_r(0)=0$, and $u,u_r,V,V_r$ depend continuously
on the shooting parameter.
Standard ODE continuation applies away from the origin.
The energy estimate below excludes finite-radius blow-up,
so these regularity and parameter-dependence properties extend
to every finite radial interval.

Define
\begin{equation*}
\E_u(r)=\frac12u'^2-\frac12r^2u^2+\frac{|u|^{p+1}}{p+1}.
\end{equation*}
Differentiating $\E_u$ and using \eqref{uode}, we obtain
\begin{equation}\label{dissipation}
 \E_u'=-\frac{n-1}{r}u'^2-r u^2\le0.
\end{equation}
Fix $R>0$. Since $p+1>2$, Young's inequality gives a constant
$C_R>0$ such that
\[
 \frac{|s|^{p+1}}{p+1}-\frac{r^2s^2}{2}
 \ge \frac{|s|^{p+1}}{2(p+1)}-C_R,
 \qquad 0\le r\le R,\quad s\in\R.
\]
Consequently, wherever the solution exists in $[0,R]$,
\[
 \frac12 u'(r)^2+\frac{|u(r)|^{p+1}}{2(p+1)}
 \le \E_u(r)+C_R
 \le \E_u(0)+C_R
 =\frac{\alpha^{p+1}}{p+1}+C_R.
\]
Thus $u$ and $u'$ remain bounded on every finite radial interval,
uniformly for $\alpha$ in compact subsets of $(0,\infty)$.
The ODE continuation theorem therefore excludes any finite
maximal radius of the existence, so every regular shot extends
to $[0,\infty)$.

For a bound state, the finite $\Sigma$ norm gives
\[
 \int_1^\infty \bigl(u'(r)^2+r^2u(r)^2\bigr)\,\dd r\leq \int_1^\infty \bigl(u'(r)^2+r^2u(r)^2\bigr)r^{n-1}\,\dd r<\infty.
\]
By averaging, we may choose $R_j\in[j,j+1]$ such that
\[
 u'(R_j)^2+R_j^2u(R_j)^2
 \le \int_j^{j+1}\bigl(u'(r)^2+r^2u(r)^2\bigr)\,\dd r
 \rightarrow0\quad \text{as }j\rightarrow\infty.
\]
Thus $u'(R_j)\to0$ and $R_j u(R_j)\to0$. Since $R_j\to\infty$,
also $u(R_j)\to0$, so each term in $\E_u(R_j)$ tends to zero.
Since $\E_u$ is nonincreasing by \eqref{dissipation}, it follows
that $\E_u(r)\to0$ as $r\to\infty$ and hence $\E_u(r)\ge0$.
If $\E_u(r_0)=0$ at a finite radius, monotonicity and the zero
limit imply $\E_u\equiv0$ on $[r_0,\infty)$.
Equation~\eqref{dissipation} then forces $u\equiv0$ on this tail,
and ODE uniqueness implies $u\equiv0$ everywhere, a contradiction.
Therefore
\begin{equation}\label{Euplus}
 \E_u(r)>0,\qquad0\le r<\infty.
\end{equation}
At any critical point $d>0$ with $u(d)\ne0$, \eqref{Euplus} gives
\[
 0<\E_u(d)
 =-\frac{d^2u(d)^2}{2}+\frac{|u(d)|^{p+1}}{p+1}.
\]
Using \eqref{uode}, we obtain
\begin{equation}\label{ucritical}
 |u(d)|^{p-1}>\frac{p+1}{2}d^2>d^2,\qquad
 u(d)u''(d)=u(d)^2\bigl(d^2-|u(d)|^{p-1}\bigr)<0.
\end{equation}
Thus every critical point on a positive nodal interval is a
strict maximum, and every critical point on a negative nodal
interval is a strict minimum.

Since $u=\alpha+O(r^2)$ and $V=1+O(r^2)$ near zero, the integral equations give, as $r\to0$,
\[
 u(r)=\alpha-\frac{\alpha^p}{2n}r^2+O(r^4),\qquad
 V(r)=1-\frac{p\alpha^{p-1}}{2n}r^2+O(r^4).
\]
The corresponding integral formulas for the derivatives yield
\[
 u'(r)=-\frac{\alpha^p}{n}r+O(r^3),\qquad
 V'(r)=-\frac{p\alpha^{p-1}}{n}r+O(r^3).
\]
All remainders are uniform for $\alpha$ in compact subsets
of $(0,\infty)$.
In particular, $u'<0$ near the origin. If $u'$ first vanishes
at a point $d$ in the first positive nodal interval, then
$u''(d)\ge0$, contradicting \eqref{ucritical}. Hence $u'<0$
throughout that interval.
Every subsequent nodal interval contains a critical point:
Rolle's theorem applies between consecutive zeros, while on the
last interval the existence follows from the zero at its finite
endpoint and the limit $u(r)\to0$ as $r\to\infty$.
There cannot be two critical points in the same nodal interval,
since two strict maxima would force an intervening local minimum,
and two strict minima would force an intervening local maximum.
Thus each nodal interval after the first contains exactly one
critical point.
Finally, every positive-radius zero is simple. Indeed,
$u(d)=u'(d)=0$ at $d>0$ would imply $u\equiv0$ by local ODE
uniqueness, contradicting $u(0)=\alpha>0$.

\begin{lemma}\label{decay}
Let $u$ be a regular solution of \eqref{uode} with finitely
many zeros in $(0,\infty)$ such that
$u(r)\to0$ as $r\to\infty$.
Then, for every $\eta\in(0,1)$, there exist
$R_\eta,C_\eta>0$ such that
\[
 |u(r)|\le C_\eta e^{-\frac{\eta}{2}r^2},\qquad
 |u'(r)|\le C_\eta r e^{-\frac{\eta}{2}r^2},
 \qquad r\ge R_\eta.
\]
In particular, $u$ is a bound state. 
\end{lemma}

\begin{proof}
By sign reflection, we may assume that $u>0$ on its last
nodal interval. Since $u(r)\to0$, we may choose $R$ sufficiently
large that
\[
 q(r):=r^2-u(r)^{p-1}>0,\qquad r\ge R.
\]
Set $h(r)=e^{-\eta r^2/2}$ and
\[
 L=-\frac{\dd^2}{\dd r^2}
   -\frac{n-1}{r}\frac{\dd}{\dd r}+q(r).
\]
Then $Lu=0$ and
\[
 Lh=\bigl((1-\eta^2)r^2+n\eta-u^{p-1}\bigr)h>0,
 \qquad r\ge R,
\]
after increasing $R$ if necessary.
Choose $C>0$ so that $u(R)\le Ch(R)$.
If $u-Ch$ is positive somewhere in $(R,\infty)$, it attains a positive maximum at some
$r_*\in(R,\infty)$. At $r_*$,
$L(u-Ch)>0$, contradicting $L(u-Ch)=-CLh<0$.
Thus $0<u\le Ch$ on $[R,\infty)$.

Now set $J(r)=r^{n-1}u'(r)$. The equation \eqref{eq:divergence}  gives $J'(r)=r^{n-1}q(r)u(r)$.
Since $0<q(r)\le r^2$ and $0<u(r)\le Ce^{-\eta r^2/2}$ on $(R,\infty)$,
we have $J'\in L^1(R,\infty)$, so $J(r)$ has a finite limit
$\ell$ as $r\to\infty$. If $\ell\ne0$, then, for all sufficiently large $r$,
\[
 |u(2r)-u(r)|
 =\left|\int_r^{2r}s^{1-n}J(s)\,\dd s\right|
 \ge \frac{|\ell|}{2}\int_r^{2r}s^{1-n}\,\dd s
 =c_n|\ell|r^{2-n},
\]
where $c_n>0$. This lower bound contradicts the exponential decay of $u$.
Thus $\ell=0$. Integrating the identity for $J'$ from $r$ to infinity gives
\[
 |u'(r)|=r^{1-n}\int_r^\infty s^{n-1}q(s)u(s)\,\dd s\le Cr^{1-n}\int_r^\infty s^{n+1}e^{-\frac{\eta s^2}{2}}\,\dd s
 \le C_\eta r e^{-\frac{\eta }{2}r^2},
\]
for sufficiently large $r$.
\end{proof}

\subsection{The transformed equation and its nodal structure}
We now introduce the change of variables
\begin{equation}\label{params}
 a=\frac1{p-1},\qquad t=\frac{r^2}{2},\qquad
 u(r)=r^{2a}w(t),\qquad v=\partial_\alpha w,
\end{equation}
and set
\[
 D=\frac{n+2}{2}+2a,\qquad
 \gamma=a\left(a+\frac{n-2}{2}\right).
\]
For convenience, write
\[
 f_0(s)=|s|^{p-1}s-s,\qquad
 F_0(s)=\frac{|s|^{p+1}}{p+1}-\frac{s^2}{2},\qquad
 \beta=\left(\frac{p+1}{2}\right)^{\frac1{p-1}}>1.
\]
Primes on $w$ and $v$ denote derivatives with respect to $t$,
whereas primes on $u$ and $V$ denote derivatives with
respect to $r$.

Differentiating \eqref{params}, we obtain
\[
 u'=2ar^{2a-1}w+r^{2a+1}w',\qquad
 u''=2a(2a-1)r^{2a-2}w
 +(4a+1)r^{2a}w'+r^{2a+2}w''.
\]
Substituting these expressions into \eqref{uode}
and dividing by $r^{2a+2}$, the equation becomes
\begin{equation}\label{wode}
w''+\frac{D-1}{t}w'+f_0(w)+\frac\gamma{t^2}w=0,
\qquad f_0(s)=|s|^{p-1}s-s.
\end{equation}
The variation satisfies
\begin{equation}\label{vode}
v''+\frac{D-1}{t}v'+\left(p|w|^{p-1}-1+\frac\gamma{t^2}\right)v=0.
\end{equation}
Set
\[
 A=2^{-a}\alpha,\qquad B=2^{-a},\qquad
 c_\alpha=\frac{\alpha^{p-1}}n.
\]
Using $w=r^{-2a}u$, $v=r^{-2a}V$ and $r^2=2t$,
the expansions of $u$ and $V$ at the origin give, as $t\rightarrow0$,
\begin{equation}\label{origexp}
\begin{split}
 w(t)=At^{-a}\bigl(1-c_\alpha t+O(t^2)\bigr),\qquad
 v(t)=Bt^{-a}\bigl(1-pc_\alpha t+O(t^2)\bigr).
\end{split}
\end{equation}
Similarly, the expansions of $u',V'$ yield
\begin{equation}\label{origdexp}
\begin{split}
 w'(t)=At^{-a-1}
 \bigl[-a+(a-1)c_\alpha t+O(t^2)\bigr],\qquad
 v'(t)=Bt^{-a-1}
 \bigl[-a+(a-1)pc_\alpha t+O(t^2)\bigr].
\end{split}
\end{equation}
These formulas describe the behavior at the singular endpoint
and will be used to evaluate the comparison functionals near
$t=0$. In particular, $v>0$ for sufficiently small $t>0$.
Since \eqref{vode} is linear with continuous coefficients on
$(0,\infty)$, a zero satisfying $v(t_0)=v'(t_0)=0$ would force
$v\equiv0$ by ODE uniqueness. Hence every zero of $v$ in
$(0,\infty)$ is simple.

Define
\[
 E_0(t)=\frac12w'(t)^2+F_0(w(t)),\qquad
 E_\gamma(t)=E_0(t)+\frac{\gamma}{2t^2}w(t)^2.
\]
Differentiating $E_\gamma$ and using \eqref{wode}, we obtain
\begin{equation*}
E_\gamma'= -\frac{D-1}{t}w'^2-\frac\gamma{t^3}w^2<0.
\end{equation*}
The inequality is strict because the zeros of $w$ are simple by ODE uniqueness.
Lemma~\ref{decay} implies $E_\gamma(\infty)=0$, so $E_\gamma>0$.
The positivity of the original energy in \eqref{Euplus} yields
\begin{equation}\label{Ehat}
 \widehat E(t):=r^{-4a-2}\E_u(r)
 =\frac12\left(w'+\frac atw\right)^2+F_0(w)>0,
 \qquad r=\sqrt{2t}.
\end{equation}
The positivity of $E_\gamma$ determines the critical-point
structure of $w$. We then use \eqref{Ehat}, together with
a comparison of the extrema of $u$ and $w$, to establish
the positivity of $E_0$.

\begin{lemma}\label{wcrit}
Every critical point $c>0$ of $w$ satisfies $w(c)w''(c)<0$.
Consequently, $w$ is strictly decreasing on its first nodal
interval and has exactly one critical point on each subsequent
nodal interval.
\end{lemma}
\begin{proof}
Let $c>0$ satisfy $w'(c)=0$. Evaluating the transformed
energy and \eqref{wode} at $c$, we obtain
\[
 w(c)w''(c)
 =-2E_\gamma(c)
  -\frac{p-1}{p+1}|w(c)|^{p+1}<0,
\]
since $E_\gamma(c)>0$.
The expansions \eqref{origexp} and \eqref{origdexp} give
$w>0$ and $w'<0$ for sufficiently small $t>0$.
Moreover, $w(t)\to0$ as $t\to\infty$ by Lemma~\ref{decay}.
The remaining assertions follow by the same critical-point
argument used for $u$ after \eqref{ucritical}.
\end{proof}

\begin{lemma}\label{E0positive}
At every critical point $c>0$ of $w$, one has $|w(c)|>\beta$.
Moreover, $E_0(t)>0$ for every $t>0$.
\end{lemma}
\begin{proof}
Fix a nodal interval $I$ of $w$ after the first, and let $c$ be its
unique critical point. The map $r\mapsto r^2/2$ takes the original
nodal interval $J=\{r>0:r^2/2\in I\}$ onto $I$. Let $d$ be the
unique critical point of $u$ in $J$ and put $t_d=d^2/2\in I$.
By \eqref{ucritical} and
the transformation \eqref{params},
\[
 |w(t_d)|^{p-1}=d^{-2}|u(d)|^{p-1}>\frac{p+1}{2},
 \qquad
 \frac{w'(t_d)}{w(t_d)}=-\frac{a}{t_d}<0.
\]
The function $|w|$ increases up to $c$ and decreases thereafter.
Consequently $c<t_d$ and $|w(c)|>|w(t_d)|>\beta$.
This proves the first assertion.

Differentiating $E_0$ and using \eqref{wode}, we find
\[
 E_0'=-\frac{D-1}{t}w'^2-\frac{\gamma}{t^2}ww'.
\]
On the increasing part of $|w|$, both terms on the right are
negative. Hence
\[
 E_0(t)>E_0(c)=F_0(w(c))>0,\qquad t\in I,\quad t<c.
\]
For $c\le t\le t_d$, we have
$|w(t)|\ge |w(t_d)|>\beta$, so $E_0(t)\ge F_0(w(t))>0$.
For $t\in I$ with $t>t_d$, the radius $r=\sqrt{2t}$ lies to the
right of $d$ in $J$. Since $u(d)u''(d)<0$, the product $uu'$ is
negative immediately to the right of $d$. It stays negative up
to the right endpoint of $J$, since neither $u$ nor $u'$ vanishes
on that part of the interval.
The same inequality holds
throughout the first nodal interval. At all these points, set
\[
 \vartheta:=-\frac{tw'}{w}
 =a-\frac{r u'}{2u}>a.
\]
Expanding the square in \eqref{Ehat} gives
\[
 E_0=\widehat E+\frac{a\vartheta-a^2/2}{t^2}w^2>0.
\]
Finally, since every zero of $w$ is simple,
$E_0=w'^2/2>0$ at every node. These cases cover all $t>0$.
\end{proof}

\begin{proposition}\label{height}
If $0<c_1<c_2$ are successive critical points of $w$, then $|w(c_1)|>|w(c_2)|$.
\end{proposition}
\begin{proof}
Set $\mu=|w(c_1)|>\beta$, where the inequality follows from
Lemma~\ref{E0positive}. Suppose, to the contrary, that
$|w(c_2)|\ge\mu$. By Lemma~\ref{wcrit}, the two critical points
lie in consecutive nodal intervals. Let $b\in(c_1,c_2]$ be the point such that $|w(b)|=\mu$. Then
$|w(t)|<\mu$ for $c_1<t<b$.

For any fixed $\eta>\beta$, set
\[
 H_\eta(t)=\frac12 w'(t)^2+F_0(w(t))-F_0(\eta)
           +\frac{\gamma}{2t^2}\bigl(w(t)^2-\eta^2\bigr).
\]
By \eqref{wode},
$H_\eta'=-(D-1)w'^2/t-\gamma(w^2-\eta^2)/t^3$.
The product rule therefore gives, for every $t>0$,
\begin{equation}\label{Hidentity}
 \left(t^{2(D-1)}H_\eta\right)'
 =t^{2D-3}\left[
 2(D-1)\bigl(F_0(w)-F_0(\eta)\bigr)
 +\frac{(D-2)\gamma}{t^2}(w^2-\eta^2)
 \right].
\end{equation}
For $|w|<\eta$, one has $F_0(w)< F_0(\eta)$ because
$F_0\le0$ on $[-\beta,\beta]$ and $F_0$ increases on
$[\beta,\infty)$.
Since $D>2$ and $\gamma>0$, taking $\eta=\mu$ gives $(t^{2(D-1)}H_\mu)'<0$ on $(c_1,b)$.
At the endpoints,
\[
 H_\mu(c_1)=0,\qquad H_\mu(b)=\frac12w'(b)^2\ge0.
\]
Integrating \eqref{Hidentity} from $c_1$ to $b$ yields
$b^{2(D-1)}H_\mu(b)<0$, a contradiction. Thus
$|w(c_1)|>|w(c_2)|$.
\end{proof}

\section{Comparison functionals and Pohozaev estimates}\label{sec:comparisons}

Throughout Sections~\ref{sec:comparisons}--\ref{sec:renewal-full},
we fix a radial $k$-node bound state $u$ with $k\ge1$.
All comparison identities and sign estimates are established
along this solution.

\subsection{Comparison identities for the shooting variation}
We adapt the comparison functionals introduced by
Tang~\cite[Section~4.2]{Tang} to the transformed equation
\eqref{wode}. The homogeneity of the inverse-square
potential allows us to retain the differential
identities for $M$ and $Q$ in the autonomous case.
Write $G(t,s)=f_0(s)+\gamma t^{-2}s$. Along the fixed solution,
we abbreviate $G(t,w(t))$ by $G$ and define, for $j\in\R$,
\begin{align}
M&=t^{D-1}(w'v-wv'), \notag
\\
Q&=t^D(w'v'+Gv)+(D-2)t^{D-1}w'v,\label{Qdef}\\
Q_j&=Q+j t^{D-1}w'v. \notag
\end{align}

\begin{lemma}\label{derivatives}
For every $t>0$,
\begin{align*}
M'=(p-1)t^{D-1}|w|^{p-1}wv, \qquad
Q'=2t^{D-1}f_0(w)v.
\end{align*}
\end{lemma}
\begin{proof}
Equations~\eqref{wode} and~\eqref{vode} give
$w''=-(D-1)t^{-1}w'-G$ and
$v''=-(D-1)t^{-1}v'-G_wv$. Thus
\[
M'=t^{D-1}(wG_w-G)v=(p-1)t^{D-1}|w|^{p-1}wv.
\]
To compute $Q'$, set $H=w'v'+Gv$, with $G_t$ denoting
the partial derivative at fixed $w$. Then
\begin{align*}
H'=w''v'+w'v''+(G_t+G_w w')v+Gv'=-\frac{2(D-1)}t w'v'+G_t v.
\end{align*}
Furthermore,
\[
(t^{D-1}w'v)'=t^{D-1}(w'v'-Gv).
\]
Consequently,
\begin{align*}
Q'&=D t^{D-1}(w'v'+Gv)-2(D-1)t^{D-1}w'v'
+t^D G_t v +(D-2)t^{D-1}(w'v'-Gv)\\
&=t^{D-1}(2G+tG_t)v
=2t^{D-1}f_0(w)v.
\end{align*}
\end{proof}
For $s\in \mathbb{R}$, write
\[
 h_1(s):=s f_0(s)-2F_0(s)
       =\frac{p-1}{p+1}|s|^{p+1}.
\]
For $s>0$, set
\[
g_1(s):=\frac{2f_0(s)}{sf_0'(s)-f_0(s)}=2a(1-s^{1-p}),\qquad
g_2(s):=\frac{2F_0(s)}{h_1(s)}=2a\left(1-\frac{p+1}{2}s^{1-p}\right).
\]
If $w\ne0$, define
\begin{equation*}
T_1=Q-g_1(|w|)M,\qquad
T_2=Q-g_2(|w|)M.
\end{equation*}
 Then
 \begin{equation*}
 Q'=g_1(|w|)M'.
 \end{equation*}
 On any interval where $w\ne0$, direct differentiation yields
\begin{equation}\label{eq:T2-signed-derivative}
 T_2'=(p-1)t^{D-1}wv
       -(p+1)\frac{ww'}{|w|^{p+1}}M.
\end{equation}
We next adapt the bridging function introduced in
\cite[Section~4.3]{Tang} to compare the shooting variation
across a zero of $w$.
\begin{lemma}\label{bridgeidentity}
For $b\in\R$, define
\[
 F_b(s):=F_0(s)-\frac{b}{2}h_1(s)=-\frac{s^2}{2}
 +\frac{1-(p-1)b/2}{p+1}|s|^{p+1}.
\]
On any interval where $w'\ne0$, set
\[
 \phi(t):=\frac{t^{D-1}v(t)}{w'(t)},\qquad
 B_b(t):=Q(t)-bM(t)-2F_b(w(t))\phi(t).
\]
Then
\begin{equation}\label{Bidentity}
 \phi'=\frac{Q_D}{t w'^2},
 \qquad
 B_b'=-2F_b(w)\frac{Q_D}{t w'^2}.
\end{equation}
Moreover, if $c>0$ is a critical point of $w$ and
$b=g_2(|w(c)|)$, then $B_b$ extends continuously to $c$, with
\begin{equation}\label{eq:bridge-endpoint}
 \lim_{t\to c}B_b(t)=T_2(c).
\end{equation}
\end{lemma}

\begin{proof}
Differentiating $\phi$ and using \eqref{wode}, we obtain
\[
\begin{aligned}
 \phi'
 &=\frac{t^{D-1}}{w'^2}
 \left(w'v'-w''v+\frac{D-1}{t}w'v\right)=\frac{t^{D-1}}{w'^2}
 \left(w'v'+Gv+\frac{2(D-1)}{t}w'v\right)
 =\frac{Q_D}{t w'^2}.
\end{aligned}
\]
Since
\[
 F_b'(s)=f_0(s)-\frac{(p-1)b}{2}|s|^{p-1}s,
\]
Lemma~\ref{derivatives} gives
\[
 (Q-bM)'=2t^{D-1}F_b'(w)v
         =2F_b'(w)w'\phi.
\]
Consequently,
\[
 B_b'
 =(Q-bM)'-2F_b'(w)w'\phi-2F_b(w)\phi'
 =-2F_b(w)\frac{Q_D}{t w'^2},
\]
which proves \eqref{Bidentity}.

Now let $w'(c)=0$ and put $\mu=|w(c)|$.
Lemma~\ref{wcrit} implies $\mu>0$ and $w''(c)\ne0$.
For $b=g_2(\mu)$, the definition of $g_2$ yields
\[
 F_b(s)=\frac{s^2}{2}
 \left[\left(\frac{|s|}{\mu}\right)^{p-1}-1\right],
 \qquad F_b(w(c))=0.
\]
As $t\to c$, $w(t)-w(c)=O((t-c)^2)$ and $w'(t)=w''(c)(t-c)+o(|t-c|)$.
Thus $F_b(w(t))=O((t-c)^2)$ and
$\phi(t)=O(|t-c|^{-1})$, so $F_b(w(t))\phi(t)\rightarrow0$.
By continuity of $Q$ and $M$,
\[
 \lim_{t\to c}B_b(t)
 =Q(c)-g_2(|w(c)|)M(c)
 =T_2(c).
\]
This proves \eqref{eq:bridge-endpoint}.
\end{proof}

\subsection{The first Pohozaev function and the logarithmic slope}
Define
\begin{equation*}
P(t):=t^D\left(w'^2+2F_0(w)+\frac\gamma{t^2}w^2\right)
+(D-2)t^{D-1}ww'.
\end{equation*}
Differentiating gives
\begin{equation}\label{Pprime}
P'=t^{D-1}h(w),\qquad
h(s):=2DF_0(s)-(D-2)sf_0(s)=\left(\frac{2D}{p+1}-(D-2)\right)|s|^{p+1}-2s^2.
\end{equation}
The coefficient
\[
\kappa=\frac{4-(D-2)(p-1)}{p+1}
=\frac{2-(n-2)(p-1)/2}{p+1}
\]
is strictly positive in the range \eqref{range}.
Thus $h$ is negative for $0<|s|<(2/\kappa)^{1/(p-1)}$ and positive
above that level.

\begin{proposition}\label{Ppositive}
For a radial $k$-node bound state with $k\ge1$,
$P(t)>0$ for all $t>0$.
\end{proposition}

\begin{proof}
We first determine the endpoint limits. By
\eqref{origexp} and \eqref{origdexp}, as $t\rightarrow0$,
\[
 P(t)
 =A^2\bigl[a^2+\gamma-a(D-2)\bigr]t^{\frac{n-2}{2}}
   +O(t^{\frac{n}{2}}).
\]
Since $a^2+\gamma-a(D-2)=0$, we obtain
$P(t)=O(t^{n/2})\to0$ as $t\to0$.
Lemma~\ref{decay} also gives $P(t)\to0$ as $t\to\infty$.

Whenever $ww'\ge0$, $P=2t^D E_\gamma+(D-2)t^{D-1}ww'>0$,
because $E_\gamma>0$ and $D>2$. This includes all zeros and
critical points of $w$, and all intervals on which $|w|$
is increasing.
It remains to consider the intervals on which $|w|$
is decreasing. By \eqref{Pprime},
\[
 P'=t^{D-1}w^2\bigl(\kappa|w|^{p-1}-2\bigr).
\]
Since $\kappa>0$, the factor
$\kappa|w|^{p-1}-2$ strictly decreases on each such
interval. Hence $P$ is monotone or first increases and
then decreases. In particular, its values are bounded
below by the smaller of its endpoint limits.
On a bounded decreasing interval after the first
critical point, both endpoint values are positive:
the left endpoint is a critical point of $w$, and
the right endpoint is a zero. Thus $P>0$ throughout
that interval. Let $\zeta_1$ be the first zero of $w$.
Then $w$ decreases from $+\infty$
to zero on $(0,\zeta_1)$. Thus $P'$ changes sign once, from
positive to negative. On the increasing part $P>P(0+)=0$,
and on the decreasing part
$P\ge P(\zeta_1)=\zeta_1^D w'(\zeta_1)^2>0$.
On the last nodal interval, let $c_k$ be the unique
critical point of $w$.
Since $P(c_k)>0$, $P(t)\to0$ as $t\to\infty$,
and $P'$ is eventually negative and changes sign
at most once, from positive to negative, we obtain
$P(t)>0$ for all $t\ge c_k$.
This completes the proof.
\end{proof}

Proposition~\ref{Ppositive} gives the useful consequence
\begin{equation}\label{Omega}
\vartheta=-\frac{tw'}w,\qquad
\vartheta'=\frac{P}{t^{D-1}w^2}
+t\frac{h_1(w)}{w^2}>0
\end{equation}
on every interval without a node.
We also record an identity relating $Q$, $P$ and $M$.
Whenever $w\ne0$, substituting
\[
 v'=\frac{w'v-t^{1-D}M}{w}
\]
into \eqref{Qdef} gives
\begin{equation}\label{eq:T2-connection}
 Q=\frac vw\bigl[P+t^Dh_1(w)\bigr]+\vartheta M.
\end{equation}

\subsection{The second Pohozaev function and a monotonicity formula}
Following the scaled Pohozaev comparisons in
\cite[Proposition 2.5 and Appendix A.2]{Tang} and
\cite{Badalucco}, we introduce a second Pohozaev quantity
that accounts for the inverse-square potential.
Its positivity will be used to establish the slope estimates
at matched heights in Section~\ref{sec:matched-slope}.

Set $\Lambda:=2D-(D-2)(p+1)=2-(n-2)(p-1)/2>0$ and define
\begin{align}
P_2^\sharp(t):={}&t^D\left[
w'(t)^2+\frac{D-2}{D}w(t)f_0(w(t))\right]
+\gamma t^{D-2}w(t)^2  +(D-2)t^{D-1}w(t)w'(t).
\label{P2sharp}
\end{align}

\begin{lemma}
\label{prop:P2sharp}
For every \(t>0\),
\begin{align}
(P_2^\sharp)'(t)
&=\frac{t^D}{D}
\left(4-\Lambda |w|^{p-1}\right)ww',
\label{P2sharpprime}\\
\left(\frac{P(t)}{t^D}\right)'
&=-\frac{D}{t^{D+1}}P_2^\sharp(t).
\label{Pover}
\end{align}
\end{lemma}
\begin{proof}
By the definitions of $P$ and $P_2^\sharp$,
\[
 P-P_2^\sharp
 =t^D\left[2F_0(w)-\frac{D-2}{D}wf_0(w)\right]
 =\frac{t^D}{D}h(w).
\]
Differentiating and using \eqref{Pprime}, we obtain
\[
 (P_2^\sharp)'
 =P'-t^{D-1}h(w)-\frac{t^D}{D}h'(w)w'
 =-\frac{t^D}{D}h'(w)w'.
\]
This proves \eqref{P2sharpprime}.
Moreover, \eqref{Pprime} and the relation above give
\[
 tP'-DP=t^Dh(w)-DP=-DP_2^\sharp.
\]
Hence
\[
 \left(\frac{P}{t^D}\right)'
 =\frac{tP'-DP}{t^{D+1}}
 =-\frac{D}{t^{D+1}}P_2^\sharp,
\]
which proves \eqref{Pover}.
\end{proof}

\begin{proposition}
\label{prop:P2sharp-positive}
For a radial $k$-node bound state with $k\ge1$,
one has $P_2^\sharp(t)>0$ for every $t>0$.
Consequently, $P(t)/t^D$ is strictly decreasing
on $(0,\infty)$.
\end{proposition}

\begin{proof}
Let $S=P_2^\sharp$ as in \eqref{P2sharp}. The expansions at the origin, together
with $a^2+\gamma-a(D-2)=0$
give $S(t)=O(t^{n/2})\rightarrow0$ as $t\rightarrow0$.
Lemma~\ref{decay} also gives $S(t)\rightarrow0$ as $t\to\infty$.

We claim that $S(t)>0$ whenever $S'(t)=0$.
By \eqref{P2sharpprime},
\[
 S'(t)=\frac{t^D}{D}ww'
       \left(4-\Lambda|w|^{p-1}\right).
\]
Thus there are three possibilities.
If $w(t)=0$, simplicity of the zero gives $S(t)=t^Dw'(t)^2>0$.
If $w'(t)=0$, Lemma~\ref{E0positive} gives
$|w(t)|>\beta>1$, and hence
\[
 S(t)=\frac{D-2}{D}t^Dw(t)^2
       \left(|w(t)|^{p-1}-1\right)
       +\gamma t^{D-2}w(t)^2>0.
\]
In the remaining case, $\Lambda|w(t)|^{p-1}=4$.
Using
\[
 S=P-\frac{t^D}{D}h(w),
 \qquad
 h(w)=\frac{\Lambda}{p+1}|w|^{p+1}-2w^2,
\]
we obtain
\[
 S(t)=P(t)+\frac{2(p-1)}{D(p+1)}t^Dw(t)^2>0
\]
by Proposition~\ref{Ppositive}. This proves the claim.
If $S$ is negative somewhere, it attains a negative minimum at some interior
point, contradicting the claim.
Thus $S\ge0$ on $(0,\infty)$. Any interior zero would
then be a local minimum and satisfy $S'=0$, again
contradicting the claim. Therefore $S>0$ everywhere.
Lemma~\ref{prop:P2sharp}, specifically \eqref{Pover}, now gives $(P/t^D)\,'<0$.
\end{proof}

\section{The shooting variation within a nodal phase}\label{firstproof}
For a $k$-node state with $k\geq1$, write $\zeta_1<\cdots<\zeta_k$ for the
successive positive zeros of $w$,
and set $\zeta_{k+1}=\infty$. By Lemma~\ref{wcrit}, each interval
$(\zeta_i,\zeta_{i+1})$ contains a unique critical point $c_i$.
In particular, $c_1$ is the first negative minimum of $w$.
We divide the profile into the finite phases
\[
 (0,c_1],\qquad (c_{i-1},c_i],\quad 2\le i\le k,
\]
and the terminal phase $(c_k,\infty)$.

The equations for $w$ and $v$, together with  the quantities
$P$, $P_2^\sharp$, $M$, $Q$, $Q_j$, $T_1$, $T_2$, $\phi$ and $B_b$, wherever defined,
are invariant under the simultaneous reflection
$(w,v)\mapsto(-w,-v)$.
Thus, when studying a noninitial finite phase, we may assume
that it runs from a positive maximum to a negative minimum,
with $w'<0$ between them. On the initial phase,
$w'<0$ on $(0,c_1)$, and the left endpoint $t=0$ is singular.
With this orientation, the incoming and outgoing branches
are the portions before and after the unique zero in the phase,
where $w>0$ and $w<0$, respectively.

\subsection{The initial phase}
\begin{proposition}\label{mainfirst}
The variation $v$ has exactly one zero $\tau$ in $(0,c_1]$.
Moreover,
\[
 0<\tau<\zeta_1,\qquad v'(\tau)<0,\qquad
 v>0\quad \text{on }(0,\tau),\qquad
 v<0\quad \text{on }(\tau,c_1].
\]
Let $b_-\in(0,\zeta_1)$ and $b_+\in(\zeta_1,c_1)$
be defined by $w(b_-)=\beta$ and $w(b_+)=-\beta$.
The comparison quantities satisfy
\begin{align*}
 M>0\quad&\text{on }(0,c_1],\qquad
 Q>0\quad \text{on }(0,b_-]\cup[b_+,c_1],\\
 Q_1>0\quad&\text{on }[\tau,c_1],\qquad
 T_2>0\quad\text{on }(0,\zeta_1).
 \end{align*}
\end{proposition}

\begin{proof}
By Lemma~\ref{wcrit}, $w'<0$ on $(0,c_1)$.
By \eqref{origexp}--\eqref{origdexp}, $v>0$ near zero.
The leading terms of $w'v$ and $wv'$ are both
$-aABt^{-2a-1}$, so $M=O(t^{n/2})$. In $Q$, the terms
$t^Dw'v'$, $\gamma t^{D-2}wv$ and $(D-2)t^{D-1}w'v$
contribute at order $t^{(n-2)/2}$, while
$t^Df_0(w)v=O(t^{n/2})$. Hence
\[
 Q=AB\bigl[a^2+\gamma-a(D-2)\bigr]t^{\frac{n-2}{2}}
     +O(t^{\frac{n}{2}})=O(t^{\frac{n}{2}}).
\]
Since $w(t)\to+\infty$ and $g_1(w(t))\to2a$, it follows that
$M(0+)=Q(0+)=0$ and $T_1=Q-g_1(w)M\to0$.
Suppose that \(v\) has no zero
 in $(0,\zeta_1)$. Then $v>0$ and $M'>0$
throughout that interval, whereas
\[
 M(\zeta_1)
 =\zeta_1^{D-1}w'(\zeta_1)v(\zeta_1)\le0,
\]
a contradiction. Let $\tau\in(0,\zeta_1)$ be its first zero.
Simplicity gives $v'(\tau)<0$, and hence
\begin{equation}\label{atTau}
 M(\tau)=-\tau^{D-1}w(\tau)v'(\tau)>0,\qquad
 Q(\tau)=\tau^Dw'(\tau)v'(\tau)>0.
\end{equation}
On $(0,\tau)$, $M'>0$, so $M>0$ there. Moreover,
\begin{equation}\label{T1p}
 T_1'=-g_1'(w)w'M>0
\end{equation}
wherever $w>0$ and $M>0$. Thus $T_1>0$ on $(0,\tau]$.

Suppose first that $\tau<b_-$. We show that  $v<0$ and $M>0$
on $(\tau,b_-]$. If $v$ reached a second zero before $M$
vanished, simplicity would give $v'>0$ there and therefore
$M=-t^{D-1}wv'<0$, a contradiction.
Nor can $M$ and $v$ vanish simultaneously, since this
forces $v'=0$. At a first zero of $M$, we consequently have
$v<0$ and $v'/v=w'/w$. By \eqref{eq:T2-connection},
\[
 Q=\frac{v}{w}\bigl[P+t^Dh_1(w)\bigr]<0,
\]
because $v/w<0$, $P>0$, and $h_1(w)>0$.
On the other hand, \eqref{T1p} gives $Q=T_1>0$ there.
This contradiction proves the claim.
Since $g_1(w)>0$ for $w\ge\beta>1$, it follows that
\[
 Q=T_1+g_1(w)M>0,\qquad  Q_1\geq Q>0
 \quad\text{on }[\tau,b_-].
\]

Set $s=\max\{\tau,b_-\}$. The preceding argument and
\eqref{atTau} give
\[
 Q_1(s)>0,\qquad B_0(s)=Q(s)>0,
\]
where the equality follows from either $v(s)=0$ or
$F_0(w(s))=0$.
We next prove that $v<0$ and $Q_1>0$ on $(s,b_+]$.
As long as these inequalities hold,
\[
 Q_D=Q_1+(D-1)t^{D-1}w'v>0.
\]
Since $F_0(w)\le0$ on $[s,b_+]$, Lemma~\ref{bridgeidentity}
gives $B_0'\ge0$ there. This identity remains valid at
$\zeta_1$, because $w'(\zeta_1)\ne0$ and $B_0$ involves
division only by $w'$.
Suppose that $Q_1$ first vanishes at $q\in(s,b_+]$ while $v<0$. Then
$B_0(q)\ge B_0(s)>0$, whereas
\begin{equation}\label{bridgecontradiction}
 \begin{aligned}
 B_0(q)
 =-q^{D-1}w'(q)v(q)
   -2F_0(w(q))\frac{q^{D-1}v(q)}{w'(q)}=-2E_0(q)\frac{q^{D-1}v(q)}{w'(q)}<0.
 \end{aligned}
\end{equation}
This is impossible. A second zero of $v$ cannot occur
before, or simultaneously with, the first zero of $Q_1$,
since at such a point $Q_1=t^Dw'v'<0$.
Thus both inequalities persist to $b_+$.
Since $F_0(w)=0$ at $\zeta_1$ and $b_+$, we also obtain
\[
 Q(\zeta_1)=B_0(\zeta_1)>0,\qquad
 Q(b_+)=B_0(b_+)>0.
\]

On $(b_+,c_1)$, we have $f_0(w)<0$, so
$Q'=2t^{D-1}f_0(w)v>0$ as long as $v<0$.
A second zero of $v$ in this interval  gives
$Q=t^Dw'v'<0$, contradicting $Q(b_+)>0$.
A zero at $c_1$ would give $Q(c_1)=0$, which is
impossible. Hence $v<0$ on $(\tau,c_1]$ and $Q(c_1)>0$.
Furthermore, $Q_1>Q>0$ on $(b_+,c_1)$, and
$Q_1(c_1)=Q(c_1)>0$.

Finally, the identity for $M'$ shows that $M$ increases
on $(0,\tau)$, decreases on $(\tau,\zeta_1)$, and increases
on $(\zeta_1,c_1)$. Since
\[
 M(\zeta_1)
 =\zeta_1^{D-1}w'(\zeta_1)v(\zeta_1)>0,
\]
we conclude that $M>0$ throughout $(0,c_1]$.
Equation \eqref{T1p} and $T_1(0+)=0$ now give $T_1>0$
on $(0,\zeta_1)$. Using $g_1(w)-g_2(w)=w^{1-p}$, we obtain $T_2=T_1+w^{1-p}M>0$ on $(0,\zeta_1)$. Since $g_1(w)>0$ for $w\ge\beta$, we also have
$Q=T_1+g_1(w)M>0$ on $(0,b_-]$.
\end{proof}

\subsection{Subsequent phases}
\begin{proposition}\label{lem:laterphase}
Let $c>0$ be a critical point of $w$. After simultaneously
replacing $(w,v)$ by $(-w,-v)$ if necessary, assume that
\[
 w(c)>\beta,\qquad Q(c)>0,\qquad M(c)>0,\qquad T_2(c)>0.
\]
Let $b_->c$ be the unique point on the decreasing positive
branch where $w(b_-)=\beta$. Then
\[
 Q,T_2>0\quad\text{on }[c,b_-].
\]

If $c_+$ is the next critical point of $w$, let $z\in(c,c_+)$
be the unique zero and
$b_+\in(z,c_+)$ the unique point where $w(b_+)=-\beta$. Then $v$ has exactly one zero
$\tau$ in $(c,c_+]$, with
\[
 c<\tau<z,\qquad v'(\tau)<0,\qquad
 v>0\quad \text{on }[c,\tau),\qquad
 v<0\quad \text{on }(\tau,c_+].
\]
Moreover,
\[
 M>0\quad \text{on }[c,c_+],\qquad Q>0\quad \text{on }[b_+,c_+],\qquad
 Q_1>0\quad \text{on }[\tau,c_+].
\]

If $c$ is the last critical point of $w$, then $v$ has
exactly one zero $\tau\in(c,\infty)$, with $v'(\tau)<0$,
$v>0$ on $[c,\tau)$ and $v<0$ on $(\tau,\infty)$.
Furthermore,
\[
 B_0(t)>0
 \quad\text{for }t>\max\{\tau,b_-\}.
\]
\end{proposition}
\begin{proof}
At $c$, Lemma~\ref{wcrit} gives $w''(c)<0$. Since
\[
 Q(c)=-c^Dw''(c)v(c),\qquad
 M(c)=-c^{D-1}w(c)v'(c),
\]
the assumptions imply $v(c)>0$ and $v'(c)<0$.
On the decreasing positive branch, as long as $v>0$,
we have $M'>0$ and hence $M\ge M(c)>0$. Moreover,
\begin{equation}\label{eq:T2-derivative}
 T_2'=(p-1)t^{D-1}wv-(p+1)w^{-p}w'M>0.
\end{equation}
If this branch ends at a node $z$, the absence of a zero of $v$
in $(c,z)$ would give $M(z)=z^{D-1}w'(z)v(z)\le0$,
contradicting $M(z)\ge M(c)>0$.
If $c$ is the last critical point, the absence of a zero of $v$
 instead implies
\[
 \left(\frac vw\right)'
 =-\frac{M}{t^{D-1}w^2}
 \le-\frac{M(c)}{t^{D-1}w^2}.
\]
By the exponential decay of $w$,
$\int_c^\infty t^{1-D}w(t)^{-2}\,\dd t=\infty$.
Integration therefore forces $v/w<0$ eventually,
again a contradiction.
In either case, let $\tau$ be the first zero of $v$ after $c$.
It lies on the positive branch, and simplicity gives
$v'(\tau)<0$. Consequently, $M(\tau)=-\tau^{D-1}w(\tau)v'(\tau)>0$ and
$Q(\tau)=\tau^Dw'(\tau)v'(\tau)>0$.
Also $T_2(\tau)>T_2(c)>0$ and
$T_2'(\tau)=-(p+1)w(\tau)^{-p}w'(\tau)M(\tau)>0$.

We next prove the asserted signs up to $b_-$.
If $\tau\ge b_-$, positivity of $T_2$ follows from
\eqref{eq:T2-derivative}, while
$Q'=2t^{D-1}f_0(w)v\ge0$ on $[c,b_-]$ gives $Q>0$.
Suppose now that $\tau<b_-$.
Set $\vartheta=-tw'/w$ on the positive branch.
We show that  $v<0$ and $T_2'>0$ on $(\tau,b_-]$.
At a first zero of $T_2'$ while $v<0$, equation
\eqref{eq:T2-signed-derivative} yields $$M=t^{D-1}h_1(w)\frac{v}{w'}.$$
Thus the last two terms in \eqref{eq:T2-connection} sum to zero,
so $Q=Pv/w<0$. Since $g_2(w)\ge0$ for $w\ge\beta$,
this gives $T_2=Q-g_2(w)M<0$, contradicting its increase
from the positive value at $\tau$.
A second zero of $v$ cannot occur first either.
At any zero of $v$ on this branch, by \eqref{eq:T2-connection},
\[
 T_2=(\vartheta-g_2(w))M.
\]
Then the factor $\vartheta-g_2(w)$ is positive at $\tau$ and
strictly increasing thereafter, by \eqref{Omega},
$g_2'>0$ and $w'<0$.
At a second zero of $v$, simplicity would give $v'>0$,
hence $M<0$ and $T_2<0$, again a contradiction.
Simultaneous zeros of $v$ and $T_2'$ are impossible because
$T_2'=-(p+1)w^{-p}w'M\ne0$ at a zero of $v$.
Thus $v<0$ and $T_2'>0$ on $(\tau,b_-]$.
In particular, $Q(b_-)=T_2(b_-)>0$.
Since $Q'\le0$ on $[\tau,b_-]$, we obtain $Q>0$ there.
Together with $Q'>0$ on $[c,\tau)$, this proves
$Q,T_2>0$ on $[c,b_-]$. It also gives $Q_1\geq Q>0$
on $[\tau,b_-]$ when $\tau<b_-$.

Put $s=\max\{\tau,b_-\}$. The preceding conclusions give $Q_1(s)>0$ and $B_0(s)=Q(s)>0$,
where the equality follows from $v(s)=0$ or $F_0(w(s))=0$.
On $(s,b_+]$ in a finite phase, or on $(s,\infty)$
in the terminal phase, one has $F_0(w)\le0$.
As long as $v<0$ and $Q_1>0$,
\[
 Q_D=Q_1+(D-1)t^{D-1}w'v>0,\qquad
 B_0'=-2F_0(w)\frac{Q_D}{tw'^2}\ge0.
\]
A second zero of $v$ would give $Q_1=t^Dw'v'<0$,
and hence require an earlier zero of $Q_1$.
At a first zero $q$ of $Q_1$ while $v<0$, however,
\eqref{bridgecontradiction} gives $B_0(q)<0$,
contrary to $B_0(q)\ge B_0(s)>0$.
Thus $v<0$, $Q_1>0$ and $B_0\ge B_0(s)>0$
persist throughout this interval.
In the terminal case, the argument applies on every finite
interval to the right of $s$ and proves all the stated conclusions.

It remains to complete the finite phase.
At $b_+$, we have $Q(b_+)=B_0(b_+)>0$.
On $(b_+,c_+)$, $f_0(w)<0$, so $Q'>0$ while $v<0$.
A second zero of $v$ before $c_+$ would give
$Q=t^Dw'v'<0$, contradicting this positivity.
A zero at $c_+$ gives $Q(c_+)=0$, which is
 impossible. Hence $v<0$ on $(\tau,c_+]$ and $Q>0$ on  $(b_+,c_+]$.
Moreover, $Q_1>Q>0$ on $(b_+,c_+)$ and
$Q_1(c_+)=Q(c_+)>0$. Combined with the preceding
intervals, this yields $Q_1>0$ on $[\tau,c_+]$.

Finally, $M(z)=z^{D-1}w'(z)v(z)>0$.
The identity for $M'$ shows that $M$ increases on $(c,\tau)$,
decreases on $(\tau,z)$, and increases on $(z,c_+)$.
Together with $M(c)>0$ and $M(z)>0$, this proves
$M>0$ on $[c,c_+]$ and completes the proof.
\end{proof}

\section{Phase renewal throughout the subcritical range}\label{sec:renewal-full}
For each finite phase considered in
Propositions~\ref{mainfirst} and~\ref{lem:laterphase},
the preceding section establishes
$Q(c_+)>0$ and $M(c_+)>0$ at its terminal extremum
$c_+$, where $c_+=c_1$ for the initial phase.
To continue the induction, it remains to prove
$T_2(c_+)>0$. We refer to this step as
\emph{phase renewal} and establish it throughout
the subcritical range \eqref{range}.

\subsection{A slope bound and a criterion for phase renewal}\label{sec:matched-slope}

Write
\[
 A_*:=a+\frac{n-2}{2},\qquad
 \delta:=1-\frac{n-2}{2}(p-1).
\]
Thus $D-2=a+A_*$ and $\gamma=aA_*$.
The second Pohozaev function provides a lower bound for the
logarithmic slope on the incoming branch at or below the next
extremal height. We also use \eqref{Hidentity} with
\[
 H_\eta(t)
 =\frac12w'(t)^2+F_0(w(t))-F_0(\eta)
  +\frac{\gamma}{2t^2}\bigl(w(t)^2-\eta^2\bigr).
\]
The identity remains valid for any fixed level $\eta\ge\beta$,
whether or not $\eta$ is an extremal height. Whenever
$|w(t)|<\eta$, we have $F_0(w(t))\le F_0(\eta)$ and
$w(t)^2-\eta^2<0$. Since $D>2$ and $\gamma>0$,
\eqref{Hidentity} therefore gives
\[
 \bigl(t^{2(D-1)}H_\eta(t)\bigr)'<0.
\]

\begin{lemma}\label{lem:matched-slope}
Consider a finite transformed phase ending at a negative
minimum $c_+$, and set $\mu=-w(c_+)>\beta$.
Let $z<c_+$ be the unique zero of $w$ in this phase, and let $t_\mu<z$ be the unique point in the same phase
such that $w(t_\mu)=\mu$.
Then, for every $t\in[t_\mu,z)$,
\[
 \vartheta(t)=-\frac{tw'(t)}{w(t)}>A_*.
\]
\end{lemma}

\begin{proof}
If the phase starts at a positive local maximum $c$,
Proposition~\ref{height} gives $w(c)>\mu$.
For the initial phase, $w(t)\to+\infty$ as $t\rightarrow0$.
Since $w$ is strictly decreasing before $z$ in the
phase and $w(z)=0$, the point $t_\mu$ exists and is unique in either case.

By Proposition~\ref{prop:P2sharp-positive}, the function
$P(t)/t^D$ is strictly decreasing. Hence, for
$t\in[t_\mu,z)$,
\[
 \frac{P(t)}{t^D}
 >
 \frac{P(c_+)}{c_+^D}
 =
 2F_0(\mu)+\frac{\gamma\mu^2}{c_+^2},
\]
where we used $w'(c_+)=0$ and the evenness of $F_0$.
On the other hand, the definition of $P$, together with
$D-2=a+A_*$ and $\gamma=aA_*$, gives
\[
 \begin{aligned}
 \frac{P(t)}{t^D}
 =2F_0(w(t))+\frac{w(t)^2}{t^2}
   \bigl[\vartheta(t)^2-(D-2)\vartheta(t)+\gamma\bigr]=2F_0(w(t))+\frac{w(t)^2}{t^2}
   (\vartheta(t)-a)(\vartheta(t)-A_*).
 \end{aligned}
\]
Since $0<w(t)\le\mu$ and $\mu>\beta$, we have
$F_0(w(t))\le F_0(\mu)$. Consequently,
\[
 \frac{P(t)}{t^D}
 >
 2F_0(\mu)+\frac{\gamma\mu^2}{c_+^2}
 >2F_0(w(t)).
\]
Thus
\begin{equation}\label{eq:strong-slope}
 (\vartheta(t)-a)(\vartheta(t)-A_*)>0,
 \qquad t\in[t_\mu,z).
\end{equation}
Since $z$ is a simple zero of $w$ and $w'(z)<0$,
we have
\[
 \lim_{t\to z^-}\vartheta(t)
 =\lim_{t\to z^-}-\frac{tw'(t)}{w(t)}
 =+\infty.
\]
On the other hand, \eqref{eq:strong-slope} excludes
$\vartheta(t)=A_*$ for every $t\in[t_\mu,z)$.
By continuity, $\vartheta(t)>A_*$ throughout
$[t_\mu,z)$.
\end{proof}

\begin{proposition}\label{lem:matched-renewal}
Consider a finite phase as in Lemma~\ref{lem:matched-slope},
and suppose that the conclusions of Proposition~\ref{mainfirst}
or Proposition~\ref{lem:laterphase} hold.
Set $\mu=|w(c_+)|>\beta$. If either $\tau\le t_\mu$ or
\[
 \tau>t_\mu\quad\text{and}\quad
 \vartheta(\tau)>g_2(\mu),
\]
then $T_2(c_+)>0$.
In particular, this conclusion holds whenever
\begin{equation}\label{eq:amplitude-renewal}
 g_2(\mu)\le A_*.
\end{equation}
Moreover, condition \eqref{eq:amplitude-renewal} holds for every
$\mu>\beta$ when $\delta\le0$. When $\delta>0$,
it is equivalent to $\mu^{p-1}\le({p+1})/{\delta}$.
\end{proposition}

\begin{proof}
Set $b=g_2(\mu)>0$ and consider the bridge function $B_b$
from Lemma~\ref{bridgeidentity}. For this choice of $b$,
\[
 -2F_b(w)
 =w^2\left[1-\left(\frac{|w|}{\mu}\right)^{p-1}\right].
\]
Since $w$ strictly decreases from $\mu$ to $-\mu$ on
$[t_\mu,c_+]$, we have $|w|<\mu$ on $(t_\mu,c_+)$.
Moreover, the phase conclusions give $v<0$ and $Q_1>0$
on $(\tau,c_+)$, and hence
$
 Q_D=Q_1+(D-1)t^{D-1}w'v>0$
 on $(\tau,c_+)$.
Thus, with $x=\max\{t_\mu,\tau\}$, the bridge identity \eqref{Bidentity} gives
\[
 B_b'
 =w^2\left[1-\left(\frac{|w|}{\mu}\right)^{p-1}\right]
   \frac{Q_D}{t\,w'^2}>0
 \quad\text{on }(x,c_+)\setminus\{z\}.
\]
The function $B_b$ is regular at $z$, since $w'(z)\ne0$.
It is therefore strictly increasing on $[x,c_+)$.

We now show that $B_b(x)>0$.
If $\tau\le t_\mu$, then $x=t_\mu$.
Since $F_b(\mu)=0$ and $b=g_2(w(t_\mu))$,
\[
 B_b(t_\mu)=Q(t_\mu)-bM(t_\mu)=T_2(t_\mu)>0,
\]
where the last inequality follows from the phase conclusions,
because $w(t_\mu)=\mu>\beta$.
If $\tau>t_\mu$, then $x=\tau$  and $\vartheta(\tau)>b$ by assumption.
Since $v(\tau)=0$, we have $\phi(\tau)=0$ and
\[
 M(\tau)=-\tau^{D-1}w(\tau)v'(\tau)>0,
 \qquad
 Q(\tau)=\vartheta(\tau)M(\tau).
\]
Consequently,
\[
 B_b(\tau)
 =Q(\tau)-bM(\tau)
 =\bigl(\vartheta(\tau)-b\bigr)M(\tau)>0.
\]
In either case, the endpoint limit \eqref{eq:bridge-endpoint} and the strict
increase of $B_b$ give
\[
 T_2(c_+)=\lim_{t\rightarrow c_+}B_b(t)>B_b(x)>0.
\]

Finally, if \eqref{eq:amplitude-renewal} holds and $\tau>t_\mu$,
Lemma~\ref{lem:matched-slope} gives
\[
 \vartheta(\tau)>A_*\ge g_2(\mu).
\]
The preceding argument therefore yields $T_2(c_+)>0$
in both cases.
 Moreover, using $A_*=a(2-\delta)$ and
$g_2(\mu)=2a-a(p+1)\mu^{1-p}$, we obtain
\[
 g_2(\mu)\le A_*
 \quad\Longleftrightarrow\quad
 \delta\le(p+1)\mu^{1-p}.
\]
The right-hand side is positive, so this condition is automatic
when $\delta\le0$. For $\delta>0$, it is equivalent to
$\mu^{p-1}\le(p+1)/\delta$.
\end{proof}

\subsection{Weighted comparisons at equal heights}
We next consider phase renewal when $\tau\le b_-$,
without imposing $g_2(\mu)\le A_*$.
Adapting the
equal-height comparisons in \cite[Lemmas 5.5--5.6]{Tang},
we compare the positive and negative branches at the same
absolute height to control the negative contributions
to the bridge integrals.

Consider a finite phase ending at a negative minimum $c_+$,
and set $\mu=|w(c_+)|>\beta$. Let $z<c_+$ be the unique zero
of $w$ in this phase, and define $b_-<z<b_+$ by
\[
 w(b_-)=\beta,\qquad w(b_+)=-\beta.
\]
Thus $\tau\le b_-$ means that the zero of $v$ occurs
at or before the positive $\beta$-level in the same phase.
Set
\[
\mathcal{J}:=Q(b_+)-Q(b_-),
\]
and recall that $\phi=t^{D-1}v/w'$.
Since $w'<0$ on $[b_-,b_+]$, the bridge integrands
are continuous across $z$, and all integrals over this
interval are understood as ordinary integrals.

\begin{lemma}\label{lem:weighted-slopes}
For $\eta\in [\beta,\mu)$, let
$t_-=t_-(\eta)<z<t_+=t_+(\eta)$ be the unique points
in the current phase satisfying $w(t_-)=\eta$ and $w(t_+)=-\eta$,
and set $d_\pm=|w'(t_\pm)|$. Then
\begin{equation}\label{eq:weighted-slopes}
 t_+^{D-1}d_+<t_-^{D-1}d_-,
 \qquad
 t_+d_+<t_-d_-,
 \qquad
 d_+<d_-.
\end{equation}
\end{lemma}

\begin{proof}
The existence and uniqueness of $t_\pm$ follow from
the strict decrease of $w$ in the phase and
Proposition~\ref{height}; for the initial phase, we use
$w(t)\to+\infty$ as $t\to0$.

For $t\in(t_-,t_+)$, we have $|w(t)|<\eta$ and
$F_0(w(t))\le F_0(\eta)$, since $\eta\ge\beta$.
Thus \eqref{Hidentity} gives $(t^{2(D-1)}H_\eta)'<0$.
At the endpoints, the evenness of $F_0$ and
$w(t_\pm)^2=\eta^2$ imply $H_\eta(t_\pm)=\frac12d_\pm^2$.
Integrating the strict differential inequality therefore yields $t_+^{2(D-1)}d_+^2<t_-^{2(D-1)}d_-^2$.
Taking square roots proves the first inequality in
\eqref{eq:weighted-slopes}. Since $D>2$ and $t_-<t_+$,
it also gives $t_+d_+
 <(t_-/t_+)^{D-2}t_-d_-
 <t_-d_-$.
Finally, $d_+<({t_-}/{t_+})d_-<d_-$,
which completes the proof.
\end{proof}

\begin{lemma}\label{lem:Phi-comparison}
Suppose that the conclusions of Proposition~\ref{mainfirst}
or Proposition~\ref{lem:laterphase} hold and that  $\mathcal J>0$.
For $\eta\in [\beta,\mu)$, define
\[
 \Phi_\pm(\eta)
 :=\frac{Q(t_\pm(\eta))}
 {t_\pm(\eta)^{D-1}d_\pm(\eta)}.
\]
Then, for every $\eta\in [\beta,\mu)$,
\[
 \Phi_+(\eta)>\Phi_-(\eta)>0.
\]
\end{lemma}

\begin{proof}
The phase estimates give $Q(t_\pm(\eta))>0$ for
$\eta\in [\beta,\mu)$, so $\Phi_\pm>0$.
At $\eta=\beta$, the assumption $\mathcal J>0$ gives
$Q(b_+)>Q(b_-)>0$. Together with
Lemma~\ref{lem:weighted-slopes}, this implies
$\Phi_+(\beta)>\Phi_-(\beta)$.

Set
\[
 \Phi_{2,\pm}(\eta)
 :=\frac{Q_2(t_\pm(\eta))}
 {t_\pm(\eta)^{D-1}d_\pm(\eta)^3}.
\]
Using $(t^{D-1}w')'=-t^{D-1}G$ and
$Q'=2t^{D-1}f_0(w)v$, we obtain
\[
 \left(\frac{Q}{t^{D-1}w'}\right)'
 =
 \frac{f_0(w)Q_2+\gamma t^{-2}wQ}
 {t^{D-1}w'^2}.
\]
Since $w(t_-)=\eta$, $w(t_+)=-\eta$, and $w'<0$,
\[
 \frac{\dd t_-}{\dd\eta}=-\frac1{d_-},
 \qquad
 \frac{\dd t_+}{\dd\eta}=\frac1{d_+}.
\]
Consequently,
\[
 \frac{\dd}{\dd\eta}(\Phi_+-\Phi_-)
 =
 f_0(\eta)(\Phi_{2,+}-\Phi_{2,-})
 +\gamma\eta
 \left(
 \frac{\Phi_+}{t_+^2d_+^2}
 -\frac{\Phi_-}{t_-^2d_-^2}
 \right).
\]

Suppose, to the contrary, that $\eta_0\in(\beta,\mu)$
is the first level at which $\Phi_+(\eta_0)=\Phi_-(\eta_0)$.
All quantities in the following comparison are evaluated
at $\eta=\eta_0$, and we write $v_\pm=v(t_\pm)$.
We claim that $\Phi_{2,+}>\Phi_{2,-}$.
If $t_-\le\tau$, then $v_-\ge0$ and $v_+<0$.
Since $w'<0$ and $Q_2=Q+2t^{D-1}w'v$, we have
$Q_2(t_-)\le Q(t_-)$ and $Q_2(t_+)>Q(t_+)$.
Thus
\[
 \Phi_{2,+}
 >\frac{\Phi_+}{d_+^2}
 =\frac{\Phi_-}{d_+^2}
 >\frac{\Phi_-}{d_-^2}
 \ge\Phi_{2,-},
\]
where we used $d_+<d_-$.
If $t_->\tau$, then $v<0$ and $Q_1>0$
throughout $[t_-,t_+]$. The identity
\[
 \left(\frac{v}{w'}\right)'
 =\frac{Q_1}{t^D w'^2}>0
\]
therefore gives
\[
 \frac{|v_+|}{d_+}>\frac{|v_-|}{d_-}.
\]
Combining this with $d_+<d_-$ yields
$|v_+|/d_+^2>|v_-|/d_-^2$.
Since
\[
 \Phi_{2,\pm}
 =\frac{\Phi_\pm}{d_\pm^2}
  +\frac{2|v_\pm|}{d_\pm^2},
\]
the equality $\Phi_+=\Phi_->0$ again gives
$\Phi_{2,+}>\Phi_{2,-}$.
Finally, $f_0(\eta_0)>0$ because $\eta_0>\beta>1$,
and Lemma~\ref{lem:weighted-slopes} gives
$t_+d_+<t_-d_-$.
Both terms in the derivative formula are therefore strictly
positive at $\eta_0$, so
\[
 \left.\frac{\dd}{\dd\eta}(\Phi_+-\Phi_-)
 \right|_{\eta=\eta_0}>0.
\]
This contradicts the nonpositive derivative at a first zero.
Hence $\Phi_+>\Phi_->0$ throughout $[\beta,\mu)$.
\end{proof}

\begin{lemma}\label{lem:early-renewal}
Suppose that the conclusions of Proposition~\ref{mainfirst}
or Proposition~\ref{lem:laterphase} hold and that $\tau\le b_-$.
Then
\[
 T_2>0\quad\text{on }[b_+,c_+].
\]
In particular, $T_2(c_+)>0$.
\end{lemma}

\begin{proof}
Since $\tau\le b_-$, the phase conclusions give
$
 Q_D=Q_1+(D-1)t^{D-1}w'v>0$ on
 $[b_-,c_+)$.
Hence $\phi'>0$ there by \eqref{Bidentity}.
At $b_\pm$, we have $F_0(w)=0$ and thus $B_0=Q$.
Integrating the bridge identity yields
\[
 \mathcal J
 =\int_{b_-}^{b_+}-2F_0(w)\phi'\,\dd t>0,
\]
because $F_0(w)<0$ on $(b_-,b_+)\setminus\{z\}$.
Lemma~\ref{lem:Phi-comparison} therefore applies.
For $\eta\in [\beta,\mu)$, set
\[
 W_\eta(s):=s^2\left[1-\left(\frac{|s|}{\eta}\right)^{p-1}\right].
\]
Since $|w|<\beta\leq\eta$ on $(b_-,b_+)$, we also have
\begin{equation}\label{eq:low-bridge-positive}
 \int_{b_-}^{b_+}W_\eta(w)\phi'\,\dd t>0.
\end{equation}

We next examine the critical points of $T_2$ on $(b_+,c_+)$.
The definitions of $T_2$ and $B_0$, together with
\eqref{eq:T2-signed-derivative}, give
\[
 T_2
 =B_0+\frac{2F_0(w)}{(p-1)ww'}T_2'.
\]
On this interval, $F_0(w)>0$, $w<0$, and $w'<0$.
If $T_2'(d)=0$, differentiation of this identity and
$B_0'=-2F_0(w)\phi'$ yield
\[
 T_2''(d)
 =(p-1)w(d)w'(d)\phi'(d)>0.
\]
Thus every zero of $T_2'$ is crossed from negative to
positive. There can be at most one such zero, since two
would require $T_2'$ to return from positive to negative.
Moreover,
\[
 T_2(b_+)=Q(b_+)>0,\qquad
 T_2'(c_+)=(p-1)c_+^{D-1}w(c_+)v(c_+)>0.
\]
If $T_2'$ has no zero in $(b_+,c_+)$, then $T_2'>0$
throughout that interval, and the conclusion follows.
Otherwise, let $d$ be its unique zero. Then $d$ is the
strict minimum of $T_2$ on $[b_+,c_+]$, and $T_2'<0$ on $(b_+,d)$.
It remains to prove $T_2(d)>0$.

Set
\[
 \eta_0=|w(d)|\in(\beta,\mu),\qquad
 \ell=t_-(\eta_0),\qquad b=g_2(\eta_0).
\]
For this choice of $b$, we have $-2F_b=W_{\eta_0}$.
Since $F_b(w)=0$ at both $\ell$ and $d$, the bridge identity gives
\begin{equation}\label{eq:minimum-bridge}
 T_2(d)
 =T_2(\ell)+\int_\ell^d W_{\eta_0}(w)\phi'\,\dd t.
\end{equation}
The phase estimates imply $T_2(\ell)>0$, since
$w(\ell)=\eta_0>\beta$.
Fix $\eta\in(\beta,\eta_0)$ and write
$t_\pm=t_\pm(\eta)$ and $d_\pm=|w'(t_\pm)|$.
We claim that
\begin{equation}\label{eq:paired-bridge-positive}
 \frac{\phi'(t_+)}{d_+}
 +\frac{\phi'(t_-)}{d_-}>0.
\end{equation}
If $Q_D(t_-)\ge0$, this follows immediately from
\eqref{Bidentity} and $Q_D(t_+)>0$.
Suppose instead that $Q_D(t_-)<0$.
Then $t_-<\tau$, so $v(t_-)>0$.
Since $M(t_-)>0$, $\vartheta(t_-)>0$, and $h_1(w(t_-))>0$,
identity \eqref{eq:T2-connection} gives
\[
 Q(t_-)>\frac{v(t_-)}{\eta}P(t_-)\quad \Longrightarrow \quad
 v(t_-)<\frac{\eta Q(t_-)}{P(t_-)}.
\]
On the other hand, $b_+<t_+<d$, so $T_2'(t_+)<0$.
By \eqref{eq:T2-signed-derivative},
\[
 M(t_+)
 >t_+^{D-1}h_1(w(t_+))
   \frac{v(t_+)}{w'(t_+)}.
\]
Since $\vartheta(t_+)<0$, it follows that
\[
 \vartheta(t_+)M(t_+)
 <-t_+^Dh_1(w(t_+))\frac{v(t_+)}{w(t_+)}.
\]
Combining this inequality with
\eqref{eq:T2-connection}, we obtain
\[
 Q(t_+)<P(t_+)\frac{v(t_+)}{-\eta}
 \quad \Longrightarrow \quad
 |v(t_+)|>\frac{\eta Q(t_+)}{P(t_+)}.
\]
Using $w'<0$, we can write \eqref{Bidentity} as
\[
 \frac{\phi'}{|w'|}
 =\frac{Q}{t|w'|^3}
  -\frac{D t^{D-2}v}{|w'|^2}.
\]
Since $Q(t_\pm)>0$, the preceding bounds imply
\[
 \frac{\phi'(t_+)}{d_+}>D\eta K_+,
 \qquad
 -\frac{\phi'(t_-)}{d_-}<D\eta K_-,
 \qquad
 K_\pm:=\frac{t_\pm^{D-2}Q(t_\pm)}
 {d_\pm^2P(t_\pm)}.
\]
To compare $K_+$ and $K_-$, put $\rho=t_+/t_->1$.
Lemma~\ref{lem:Phi-comparison},
Proposition~\ref{prop:P2sharp-positive}, and
Lemma~\ref{lem:weighted-slopes} give, respectively,
\[
 \frac{Q(t_+)}{Q(t_-)}
 >\rho^{D-1}\frac{d_+}{d_-},
 \qquad
 \frac{P(t_-)}{P(t_+)}>\rho^{-D},
 \qquad
 \frac{d_-}{d_+}>\rho^{D-1}.
\]
Consequently,
\[
 \frac{K_+}{K_-}
 =\rho^{D-2}
   \frac{Q(t_+)}{Q(t_-)}
   \frac{P(t_-)}{P(t_+)}
   \left(\frac{d_-}{d_+}\right)^2
 >\rho^{2D-4}>1.
\]
Here the last inequality uses $D>2$.
This proves \eqref{eq:paired-bridge-positive}.

Changing variables on the two portions where $|w|\ge\beta$,
we obtain
\begin{align*}
 \int_\ell^{b_-}W_{\eta_0}(w)\phi'\,\dd t
  +\int_{b_+}^{d}W_{\eta_0}(w)\phi'\,\dd t
 =
 \int_\beta^{\eta_0}W_{\eta_0}(\eta)
 \left[
  \frac{\phi'(t_+(\eta))}{d_+(\eta)}
  +\frac{\phi'(t_-(\eta))}{d_-(\eta)}
 \right]\dd\eta>0.
\end{align*}
Combining this with \eqref{eq:low-bridge-positive} and
\eqref{eq:minimum-bridge}, we conclude that
$T_2(d)>T_2(\ell)>0$.
Since $d$ is the minimum, $T_2>0$ on $[b_+,c_+]$.
\end{proof}

\subsection{Phase renewal for \texorpdfstring{$1<p\le3$}{1 < p <= 3}}
For $n\ge3$, the condition $\delta\le0$ is equivalent to
$p\ge n/(n-2)$, and phase renewal in this range follows
from Proposition~\ref{lem:matched-renewal}.
Thus the remaining higher-dimensional cases satisfy
\[
 1<p<\frac{n}{n-2}\le3.
\]
In dimension two, however, $\delta=1$ for every $p>1$.
We therefore first establish phase renewal for $1<p\le3$,
covering all dimensional cases, and then
treat $n=2$, $p>3$ in the next subsection.
By Lemma~\ref{lem:early-renewal}, it suffices to consider
$\tau>b_-$. We use the energy $H_\mu$, with
$\mu=|w(c_+)|>\beta$, to obtain a slope estimate that yields
phase renewal in this range.

\begin{lemma}\label{lem:late-slope}
Suppose that the conclusions of Proposition~\ref{mainfirst}
or Proposition~\ref{lem:laterphase} hold, and that $\tau>b_-$.
Set
$s=w(\tau)\in(0,\beta)$. Then
\begin{equation}\label{eq:late-slope}
 \vartheta(\tau)^2
 >
 \gamma\left(\frac{\mu^2}{s^2}-1\right)
 +\frac{2\tau^2}{s^2}\bigl(F_0(\mu)-F_0(s)\bigr)
 >
 \gamma\left[\left(\frac{\mu}{\beta}\right)^2-1\right].
\end{equation}
Consequently, if
\begin{equation}\label{eq:late-algebraic}
 \gamma\left[\left(\frac{\mu}{\beta}\right)^2-1\right]
 \ge g_2(\mu)^2,
\end{equation}
then $T_2(c_+)>0$.
\end{lemma}

\begin{proof}
Since $w$ strictly decreases from $s$ at $\tau$ to $-\mu$
at $c_+$, we have $|w(t)|<\mu$ and $F_0(w(t))<F_0(\mu)$ for $t\in [\tau,c_+)$.
By \eqref{Hidentity}, $(t^{2(D-1)}H_\mu)'<0$.
Moreover, $w'(c_+)=0$ and $w(c_+)=-\mu$ imply
$H_\mu(c_+)=0$. Hence
\[
 \tau^{2(D-1)}H_\mu(\tau)
 >c_+^{2(D-1)}H_\mu(c_+)=0.
\]
Expanding $H_\mu(\tau)$ and using
$\vartheta(\tau)=-\tau w'(\tau)/s$, we obtain
\[
 0<
 \frac{2\tau^2}{s^2}H_\mu(\tau)
 =
 \vartheta(\tau)^2
 -\frac{2\tau^2}{s^2}\bigl(F_0(\mu)-F_0(s)\bigr)
 -\gamma\left(\frac{\mu^2}{s^2}-1\right).
\]
This proves the first inequality in \eqref{eq:late-slope}.
The second follows from $0<s<\beta<\mu$,
$F_0(s)<0<F_0(\mu)$, and $\gamma>0$.
Assume now that \eqref{eq:late-algebraic} holds.
Since $\vartheta(\tau)>0$, combining
\eqref{eq:late-slope} and \eqref{eq:late-algebraic} gives $$\vartheta(\tau)>g_2(\mu).$$
As $\tau>b_->t_\mu$, Proposition~\ref{lem:matched-renewal}
yields $T_2(c_+)>0$.
\end{proof}

\begin{proposition}\label{prop:cubic-renewal}
Let $n\ge2$ and $p$ satisfy \eqref{range} with $p\le3$.
Every finite phase satisfying the conclusions of
Proposition~\ref{mainfirst} or Proposition~\ref{lem:laterphase}
has $T_2(c_+)>0$.
\end{proposition}

\begin{proof}
If $\tau\le b_-$, the conclusion follows from
Lemma~\ref{lem:early-renewal}.
We therefore assume $\tau>b_-$, so
$w(\tau)\in (0,\beta)$.

Set $q=p-1\in(0,2]$. Recall that
\[
 a=\frac1q,\qquad
 \delta=1-\frac{n-2}{2}q\le1,\qquad
 \gamma=a^2(2-\delta),\qquad
 \beta^q=\frac{q+2}{2}.
\]
If $\delta\le0$, Proposition~\ref{lem:matched-renewal}
gives $T_2(c_+)>0$.
For $\delta>0$, the same lemma applies whenever
$\mu^q\le(q+2)/\delta$.
It remains to consider
\[
 0<\delta\le1,\qquad
 \mu^q>\frac{q+2}{\delta}.
\]
Define
\[
 x:=\frac{q+2}{\mu^q}\in(0,\delta).
\]
Then $g_2(\mu)=a(2-x)$ and
$(\mu/\beta)^2=(2/x)^{2/q}$.
Since $q\in (0,2]$ and $x\in (0,1)$, we have $(2/x)^{2/q}\geq 2/x$.
Moreover,
\[
 \begin{aligned}
 (2-\delta)\left(\frac2x-1\right)-(2-x)^2=
 \frac{2-x}{x}
 \left[(1-\delta)+(1-x)^2\right]>0,
 \end{aligned}
\]
because $\delta\le1$ and $0<x<1$.
Consequently,
\[
 \begin{aligned}
 \gamma\left[
 \left(\frac{\mu}{\beta}\right)^2-1
 \right]
 =a^2(2-\delta)
   \left[\left(\frac2x\right)^{\frac{2}{q}}-1\right]\ge a^2(2-\delta)\left(\frac2x-1\right)>a^2(2-x)^2
 =g_2(\mu)^2.
 \end{aligned}
\]
Thus \eqref{eq:late-algebraic} holds.
Lemma~\ref{lem:late-slope}
yields $T_2(c_+)>0$, completing the proof.
\end{proof}

\subsection{Phase renewal in dimension two for
\texorpdfstring{$p>3$}{p > 3}}
For $n=2$ and $p>3$, Proposition~\ref{lem:matched-renewal}
gives phase renewal when $\mu^{p-1}\le p+1$,
where $\mu=|w(c_+)|>\beta$.
For the remaining case, we retain the contribution of
$F_0(\mu)$ in the integrated identity \eqref{Hidentity}
to obtain a stronger lower bound for the logarithmic
slope and establish phase renewal.

\begin{lemma}\label{lem:fullplanar-slope}
Let $n=2$ and $q=p-1>2$, so that $a=1/q$, $D=2+2a$, $\gamma=a^2$.
Suppose that $\mu^q> q+2$, and let $z<c_+$ be the unique
zero of $w$ in the current finite phase.
Then every point $t_0<z$ in this phase with
$w(t_0)\in (0,\beta)$ satisfies
\begin{equation}\label{eq:fullplanar-slope}
 \vartheta(t_0)>2a>g_2(\mu).
\end{equation}
\end{lemma}

\begin{proof}
Fix $t_0$ as above and write
\[
 s:=w(t_0),\qquad
 \vartheta_0:=\vartheta(t_0),\qquad
 L:=\frac{z}{t_0}>1,\qquad K:=t_0^2s^q.
\]
Let $U(t)=(2t)^a w(t)$ be the original profile expressed
in the variable $t$, with the same choice of sign.
We have $U>0$ and $U'<0$ on $[t_0,z)$.
Indeed, since $0<w(t)\le s<\beta$ on $[t_0,z)$, we have
$F_0(w(t))<0$. The positivity of $\widehat E$ therefore
implies $w'+aw/t\ne0$, and hence $U'\ne0$ on this interval.
Since $U'(z)=(2z)^aw'(z)<0$, continuity gives
$U'<0$ throughout $[t_0,z)$.
Thus, for $t\in [t_0,z)$,
\begin{equation}\label{eq:profile-decay-before-node}
 \begin{gathered}
 0<w(t)\le s\left(\frac{t_0}{t}\right)^a<\beta,\qquad
 \vartheta_0
 =a-\frac{t_0U'(t_0)}{U(t_0)}>a.
 \end{gathered}
\end{equation}

Since $w$ strictly decreases from $s$ to $-\mu$
on $[t_0,c_+]$, we have $|w(t)|<\mu$ and $F_0(w(t))<F_0(\mu)$ for $t\in [t_0,c_+)$.
Using $H_\mu(c_+)=0$, we integrate \eqref{Hidentity} to obtain
\[
 t_0^{2(D-1)}H_\mu(t_0)
 =
 \int_{t_0}^{c_+}t^{2D-3}
 \left[
  2(D-1)\bigl(F_0(\mu)-F_0(w)\bigr)
  +\frac{2a^3}{t^2}(\mu^2-w^2)
 \right]\dd t.
\]
Both contributions are positive.
Restricting the integral to $[t_0,z]$, where $F_0(w)\le0$,
and applying \eqref{eq:profile-decay-before-node}, we get
\begin{align}
 \frac{2t_0^2H_\mu(t_0)}{a^2s^2}
 &\ge
 \frac{2t_0^2F_0(\mu)}{a^2s^2}(L^{2+4a}-1)
 +4a\int_1^L h^{4a-1}
 \left(\frac{\mu^2}{s^2}-h^{-2a}\right)\dd h
 \notag\\
 &=
 \frac{2t_0^2F_0(\mu)}{a^2s^2}(L^{2+4a}-1)
 +\frac{\mu^2}{s^2}(L^{4a}-1)-2(L^{2a}-1),
 \label{eq:retained-energy-integrals}
\end{align}
where we used $h=t/t_0$ and $D=2+2a$.
By the definition of $H_\mu$,
\[
 \frac{2t_0^2H_\mu(t_0)}{a^2s^2}
 =
 \frac{\vartheta_0^2}{a^2}
 +\frac{2t_0^2\bigl(F_0(s)-F_0(\mu)\bigr)}{a^2s^2}
 +1-\frac{\mu^2}{s^2}.
\]
Substituting this into \eqref{eq:retained-energy-integrals}
and using $F_0(s)<0$ yields
\begin{equation}\label{eq:retained-energy-bound}
 \frac{\vartheta_0^2}{a^2}
 >
 \frac{\mu^2}{s^2}L^{4a}-2L^{2a}+1
 +\frac{2t_0^2F_0(\mu)}{a^2s^2}L^{2+4a}.
\end{equation}
Suppose, to the contrary, that $\vartheta_0\le2a$.
Since $\vartheta_0>a$ and $\mu>s$, the preceding estimate \eqref{eq:retained-energy-bound} gives
\[
 4>
 (L^{2a}-1)^2
 +\frac{2t_0^2F_0(\mu)}{a^2s^2}L^{2+4a}.
\]
Both terms on the right are nonnegative. Hence
\begin{equation}\label{eq:two-node-bounds}
 a\log L<\frac12\log3,
 \qquad
 \frac{2t_0^2F_0(\mu)}{a^2s^2}L^{2+4a}<4.
\end{equation}
Furthermore,
\[
 \frac{2F_0(\mu)}{s^{q+2}}
 =
 \frac{\mu^2}{s^2}
 \frac{2\mu^q/(q+2)-1}{s^q}
 >\frac{2}{q+2},
\]
because $\mu>s$, $\mu^q> q+2$, and
$s^q<\beta^q=(q+2)/2$.
Using $a=1/q$, $q>2$, and $K=t_0^2s^q$, the second inequality
in \eqref{eq:two-node-bounds} therefore implies
\begin{equation}\label{eq:nonlinear-node-bound}
 KL^2<KL^{2+4a}
 <\frac{2(q+2)}{q^2}<2.
\end{equation}

We now use the original planar equation,
\[
 -(tU')'=\frac12(U^p-2tU).
\]
Since $0\leq U(t)\le U(t_0)$ on $[t_0,z]$, integration gives $tU'(t)\ge t_0U'(t_0)
 -\frac12U(t_0)^p(t-t_0)$.
Integrating once more and using \eqref{eq:profile-decay-before-node} and $U(t_0)^q=2t_0s^q$,
we obtain
\[
 \frac{U(ht_0)}{U(t_0)}
 \ge
 1-(\vartheta_0-a)\log h-K(h-1-\log h),
 \qquad 1\le h\le L.
\]
Since $U(z)=0$, evaluation at $h=L$ yields
\begin{equation}\label{eq:node-necessary}
 1\le
 (\vartheta_0-a)\log L+K(L-1-\log L).
\end{equation}
For $L\ge1$, we have $L-1-\log L\le{(L^2-1)}/{8}$, since equality holds at $L=1$ and $\frac{\dd}{\dd L}
 ((L^2-1)/{8}-L+1+\log L)
 =(L-2)^2/{4L}\ge0$.
As $\vartheta_0-a\le a$, estimates
\eqref{eq:two-node-bounds} and
\eqref{eq:nonlinear-node-bound} now give
\[
 \begin{aligned}
 (\vartheta_0-a)\log L+K(L-1-\log L)
 \le a\log L+\frac{K(L^2-1)}8<\frac12\log3+\frac14<1,
 \end{aligned}
\]
contradicting \eqref{eq:node-necessary}.
Therefore $\vartheta_0>2a$.
Finally, $g_2(\mu)=2a-a(q+2)\mu^{-q}<2a$,
which proves \eqref{eq:fullplanar-slope}.
\end{proof}

\begin{proposition}
\label{prop:fullplanar-renewal}
Let $n=2$ and $p>3$. Every finite phase satisfying the conclusions of
Proposition~\ref{mainfirst} or Proposition~\ref{lem:laterphase} has
$T_2(c_+)>0$.
\end{proposition}
\begin{proof}
Put $q=p-1>2$. Since $n=2$, we have $\delta=1$.
Proposition~\ref{lem:matched-renewal} therefore gives
$T_2(c_+)>0$ whenever $\mu^q\le q+2$.
If $\tau\le b_-$, the conclusion follows instead from
Lemma~\ref{lem:early-renewal}.
It remains to consider
\[
 q>2,\qquad\mu^q>q+2,\qquad \tau>b_-,
\]
so that $w(\tau)\in(0,\beta)$.
Applying Lemma~\ref{lem:fullplanar-slope} with $t_0=\tau$,
we obtain $$\vartheta(\tau)>2a>g_2(\mu).$$ Since $\tau>b_->t_\mu$, the conclusion follows from
Proposition~\ref{lem:matched-renewal}.
\end{proof}

\section{Terminal separation and prescribed-node uniqueness}\label{sec:tail}
Throughout this section, let $u(\cdot,\alpha)$ denote the
regular solution of \eqref{uode} with central value $\alpha>0$,
and set
\[
 N(\alpha):=\#\{r>0:u(r,\alpha)=0\}\in\mathbb N_0\cup\{\infty\}.
\]
Let $u(\cdot,\alpha_*)$ be a $k$-node bound state with $k\geq1$ and set
$\sigma=(-1)^k$, the sign of $u(\cdot,\alpha_*)$ on its last
nodal interval. We first show that the shooting variation
$V=\partial_\alpha u$ satisfies
\begin{equation}\label{eq:tailsign}
 \sigma V(R,\alpha_*)<0,\qquad
 \sigma V_r(R,\alpha_*)<0
\end{equation}
for all sufficiently large $R$. Combining these inequalities
with a uniform bound on the critical radii at which the energy
is nonnegative, we prove that $N(\alpha)$ jumps from $k$
to $k+1$ as $\alpha$ increases through $\alpha_*$.
This local separation yields global uniqueness for each
prescribed nodal number.

\subsection{Asymptotic signs of the shooting variation}
\begin{lemma}\label{lem:tailbridge}
Let $u(\cdot,\alpha_*)$ be a $k$-node bound state with
$k\ge1$, and set $\sigma=(-1)^k$.
Suppose that
\[
\sigma v(t)<0,\qquad B_0(t)>0
\]
for all sufficiently large $t$.
Then \eqref{eq:tailsign} holds for all sufficiently
large $R$.
\end{lemma}

\begin{proof}
Replacing $(w,v)$ by $(\sigma w,\sigma v)$ and
retaining the same notation, we may assume that
$w>0$ and $v<0$ for all sufficiently large $t$.
By Lemma~\ref{wcrit}  and the exponential decay of $w$, we may choose
$s>0$ sufficiently large that
\[
 0<w<\beta,\qquad w'<0,\qquad
 v<0,\qquad B_0>0
 \quad\text{on }[s,\infty).
\]
By the definitions of $Q_1$ and $B_0$,
\[
 Q_1-B_0
 =t^{D-1}w'v+2F_0(w)\phi=\bigl(w'^2+2F_0(w)\bigr)\phi
 =2E_0\phi>0,
\]
where $\phi=t^{D-1}v/w'>0$ and $E_0>0$ by
Lemma~\ref{E0positive}. Hence $Q_D=Q_1+(D-1)t^{D-1}w'v>0$.
Since $F_0(w)<0$, the bridge identity
\eqref{Bidentity} gives $B_0'>0$. Consequently,
\begin{equation}\label{eq:Q1-tail-lower}
 Q_1(t)>B_0(t)\ge B_0(s)>0,
 \qquad t\ge s.
\end{equation}

We claim that $v'(t)<0$ for all sufficiently large $t$.
Indeed, since $w(t)\to0$ as $t\to\infty$, increasing $s$
if necessary, we obtain from \eqref{vode} that
\[
 (t^{D-1}v')'
 =t^{D-1}\left(1-pw^{p-1}
              -\frac{\gamma}{t^2}\right)v<0,
 \qquad t\ge s.
\]
Thus $t^{D-1}v'$ is strictly decreasing on $[s,\infty)$. If $v'$ is
not eventually negative, then
\[
 v(s)\le v(t)<0,\qquad
 0\le v'(t)\le
 \left(\frac{s}{t}\right)^{D-1}v'(s)\leq v'(s),
 \qquad t\ge s.
\]
Thus both $v$ and $v'$ are bounded on $[s,\infty)$.
On the other hand, \eqref{params} and Lemma~\ref{decay}
give, for any fixed $\eta\in(0,1)$,
\[
 |w(t)|+|w'(t)|
 \le C_\eta t^{-a}e^{-\eta t}
\]
for all sufficiently large $t$. Since $G(t,w)=O(w)$
as $t\to\infty$, it follows that
\[
 \begin{aligned}
 |Q_1(t)|
 =\left|t^D(w'v'+Gv)
       +(D-1)t^{D-1}w'v\right|\le Ct^D\bigl(|w'|+|w|\bigr)
 \le C_\eta t^{D-a}e^{-\eta t}
 \rightarrow0\quad \text{as }t\to \infty,
 \end{aligned}
\]
contradicting \eqref{eq:Q1-tail-lower}.
Hence $v'(t)<0$ for all sufficiently large $t$.

Finally, returning to the original variable
$r=\sqrt{2t}$, we obtain
\[
 \begin{aligned}
 \sigma V(r,\alpha_*)&=r^{2a}v(t)<0,\qquad
 \sigma V_r(r,\alpha_*)
 =r^{2a+1}\left(v'(t)+\frac{a}{t}v(t)\right)<0
 \end{aligned}
\]
for all sufficiently large $r$.
This proves \eqref{eq:tailsign}.
\end{proof}

\subsection{Critical radii and the nodal count}

\begin{lemma}\label{lem:shotclassification}
For every compact set $K\subset(0,\infty)$, there exists
$R_K>0$ such that, for every $\alpha\in K$,
\[
 u_r(r,\alpha)=0,\qquad \E_u(r)\ge0
 \quad\Longrightarrow\quad r<R_K.
\]
Moreover, $N(\alpha)<\infty$ for every $\alpha>0$,
and $N$ is locally constant at every $\alpha$ for which
$u(\cdot,\alpha)$ is not a bound state.
\end{lemma}

\begin{proof}
By \eqref{dissipation} and $n\ge2$, we have
\[
 \begin{aligned}
 \frac{\dd}{\dd r}\bigl(\E_u+u^2\bigr)
 =-\frac{n-1}{r}u'^2-ru^2+2uu'=-\frac{n-2}{r}u'^2
   -\frac1r(u'-ru)^2\le0.
 \end{aligned}
\]
Consequently, whenever $\E_u(r)\ge0$ and $\alpha\in K$,
\[
 \begin{aligned}
 u(r)^2
 \le \E_u(r)+u(r)^2\le \E_u(0)+\alpha^2
 =\frac{\alpha^{p+1}}{p+1}+\alpha^2
 \le C_K,
 \end{aligned}
\]
where
\[
 C_K:=\max_{\alpha\in K}
 \left(\frac{\alpha^{p+1}}{p+1}+\alpha^2\right).
\]
Let $d>0$ be a critical point of $u$ with $\E_u(d)\ge0$.
Then $u(d)\ne0$. Evaluating the energy at $d$,
we obtain
\[
 0\le\E_u(d)
 =u(d)^2\left(\frac{|u(d)|^{p-1}}{p+1}
              -\frac{d^2}{2}\right).
\]
It follows that
\[
 d^2\le\frac{2}{p+1}|u(d)|^{p-1}
 \le\frac{2}{p+1}C_K^{\frac{p-1}{2}}.
\]
This proves the first assertion.

We next prove that every regular solution has finitely
many zeros. Since $u(0)=\alpha>0$ and all positive-radius
zeros are simple, the zeros cannot accumulate on any
bounded interval.
If $\E_u(R)<0$ for some $R>0$, then energy monotonicity
gives $\E_u(r)\le\E_u(R)<0$ for every $r\ge R$.
Hence $u$ has no zeros in $[R,\infty)$, since at any
zero $z$, one has $\E_u(z)=u'(z)^2/2>0$.
In particular, $N(\alpha)<\infty$.
Suppose now that $\E_u(r)\ge0$ for all $r\ge0$.
Applying the first assertion with $K=\{\alpha\}$, we see that every critical point of $u$ lies in $[0,R_K)$.
Consequently, $u'(r)\ne0$ for every $r\ge R_K$.
Thus $u$ is strictly monotone on $[R_K,\infty)$
and has at most one zero there, so
$N(\alpha)<\infty$. Moreover, integrating
\eqref{dissipation} and using $\E_u\ge0$, we obtain
\[
 \int_0^\infty r u(r)^2\,\dd r\le\E_u(0)<\infty.
\]
The monotonicity of $u$ on $[R_K,\infty)$ then implies
that $u(r)\to0$ as $r\to\infty$.
Hence $u$ is a bound state by Lemma~\ref{decay}.


Finally, fix $\alpha_0>0$ and $R>0$ such that
$u(R,\alpha_0)\ne0$. Let $z_1<\cdots<z_m$ be the zeros
of $u(\cdot,\alpha_0)$ in $(0,R)$. By the simplicity of
these zeros, we may choose pairwise disjoint intervals
$[a_i,b_i]\subset(0,R)$ containing $z_i$ such that $u(a_i,\alpha_0)u(b_i,\alpha_0)<0$ and $u_r(r,\alpha_0)\ne0$ for $r\in[a_i,b_i]$.
Moreover, setting
\[
 K_R=[0,R]\setminus\bigcup_{i=1}^m(a_i,b_i),
\]
we have $\min_{r\in K_R}|u(r,\alpha_0)|>0$.
By continuous dependence on $\alpha$ in $C^1([0,R])$,
these inequalities persist for $\alpha$ sufficiently
close to $\alpha_0$. Hence $u(\cdot,\alpha)$ has exactly
one zero in each $(a_i,b_i)$ and none in $K_R$. Thus
\begin{equation}\label{eq:compact-node-count}
 \#\{r\in(0,R):u(r,\alpha)=0\}
 =\#\{r\in(0,R):u(r,\alpha_0)=0\}.
\end{equation}
Suppose now that $u(\cdot,\alpha_0)$ is not a bound state.
By the preceding argument, there exists $R>0$ such that
$\E_{u(\cdot,\alpha_0)}(R)<0$, which implies
$u(R,\alpha_0)\ne0$. By continuity and
 monotonicity, for all $\alpha$ sufficiently close
to $\alpha_0$, $\E_{u(\cdot,\alpha)}(r)
 \le \E_{u(\cdot,\alpha)}(R)<0$ for every $r\ge R$.
Consequently, $u(\cdot,\alpha)$ has no zeros in
$[R,\infty)$. Combining this with
\eqref{eq:compact-node-count}, we conclude that
$N(\alpha)=N(\alpha_0)$.
\end{proof}

\begin{lemma}\label{lem:oneextra}
Let $u(\cdot,\alpha_*)$ be a bound state with exactly
$m\ge0$ zeros.
Then, for all $\alpha$ sufficiently close
to $\alpha_*$,
\[
 m\le N(\alpha)\le m+1.
\]
Moreover,
for every integer $j\ge1$, the set
\[
 \mathcal S_j:=\{\alpha>0:N(\alpha)\ge j\}
\]
is open in $(0,\infty)$.
\end{lemma}

\begin{proof}
Fix a compact neighborhood $K\subset(0,\infty)$ of
$\alpha_*$ and let $R_K$ be given by
Lemma~\ref{lem:shotclassification}.
Choose $R>R_K$ sufficiently large that
$u(r,\alpha_*)\ne0$ for all $r\ge R$.
By \eqref{eq:compact-node-count} and continuous dependence,
for all $\alpha$ sufficiently close to $\alpha_*$,
we have $\alpha\in K$, $u(R,\alpha)\ne0$, and $\#\{r\in(0,R):u(r,\alpha)=0\}=m$.
In particular, $N(\alpha)\ge m$.
Suppose that $u=u(\cdot,\alpha)$ has two consecutive
zeros $z_1<z_2$ in $(R,\infty)$. By Rolle's theorem,
there exists $d\in(z_1,z_2)$ such that $u'(d)=0$.
Since the energy is nonincreasing and $z_2$ is a simple
zero, we obtain
\[
 \E_u(d)\ge\E_u(z_2)
 =\frac12u'(z_2)^2>0.
\]
This contradicts Lemma~\ref{lem:shotclassification},
since $d>R_K$. Hence $N(\alpha)\le m+1$.

Finally, let $\alpha_0\in\mathcal S_j$ and choose
$R>0$ beyond the $j$th zero of $u(\cdot,\alpha_0)$
such that $u(R,\alpha_0)\ne0$.
By \eqref{eq:compact-node-count}, every sufficiently
close solution has at least $j$ zeros in $(0,R)$.
Thus $\mathcal S_j$ is open in $(0,\infty)$.
\end{proof}

\subsection{From local separation to global uniqueness}

\begin{proposition}\label{prop:jump}
Let $u(\cdot,\alpha_*)$ be a $k$-node bound state,
$k\ge1$, satisfying \eqref{eq:tailsign}.
Then there exists $\varepsilon\in(0,\alpha_*)$ such that
\[
 N(\alpha)=
 \begin{cases}
 k,   &\alpha_*-\varepsilon<\alpha<\alpha_*,\\
 k+1, &\alpha_*<\alpha<\alpha_*+\varepsilon.
 \end{cases}
\]
\end{proposition}

\begin{proof}
Set $\sigma=(-1)^k$ and write
\[
 Y_*(r):=\sigma u(r,\alpha_*),\qquad
 Y_\alpha(r):=\sigma u(r,\alpha).
\]
Since $u(\cdot,\alpha_*)$ is a $k$-node bound state,
we may choose $R>0$ beyond its last zero such that
\eqref{eq:tailsign} holds, $R^2>p$, and $0<Y_*(r)<1/2$, $ Y_*'(r)<0$ for every $r\ge R$.
By \eqref{eq:compact-node-count} and continuous dependence,
for $\alpha$ sufficiently close to $\alpha_*$,
\[
 \#\{r\in(0,R):u(r,\alpha)=0\}=k,
 \qquad 0<Y_\alpha(R)<1,\qquad Y_\alpha'(R)<0.
\]

For $\alpha\ne\alpha_*$, define
\[
 Z_\alpha(r):=
 \frac{Y_*(r)-Y_\alpha(r)}{\alpha-\alpha_*}.
\]
By differentiability with respect to $\alpha$ and
\eqref{eq:tailsign},
\[
 \begin{aligned}
 \lim_{\alpha\to\alpha_*}Z_\alpha(R)
 =-\sigma V(R,\alpha_*)>0,\qquad
 \lim_{\alpha\to\alpha_*}Z_\alpha'(R)=-\sigma V_r(R,\alpha_*)>0.
 \end{aligned}
\]
Thus, for all sufficiently small
$|\alpha-\alpha_*|>0$, $Z_\alpha(R)>0$ and $Z_\alpha'(R)>0$.
Let $[R,T_\alpha)$ be the maximal interval on which
$0<Y_\alpha<1$. Applying \eqref{eq:divergence} to $Y_*$ and $Y_\alpha$,
subtracting the resulting equations and dividing by
$\alpha-\alpha_*$, we obtain
\begin{equation}\label{eq:tail-difference}
 (r^{n-1}Z_\alpha')'
 =r^{n-1}q_\alpha(r)Z_\alpha,
\end{equation}
where
\[
 \begin{aligned}
 q_\alpha(r)
 =r^2-p\int_0^1
 \bigl((1-s)Y_*(r)+sY_\alpha(r)\bigr)^{p-1}\,\dd s\ge r^2-p\geq R^2-p>0.
 \end{aligned}
\]
Suppose that $Z_\alpha$ has a first zero
$r_0\in(R,T_\alpha)$.
Since $Z_\alpha>0$ on $[R,r_0)$ and $q_\alpha>0$,
\eqref{eq:tail-difference} gives $(r^{n-1}Z_\alpha')'>0$ on $[R,r_0)$.
Hence $r^{n-1}Z_\alpha'(r)
 \ge R^{n-1}Z_\alpha'(R)>0$ for every $R\le r<r_0$,
which implies $Z_\alpha(r_0)\ge Z_\alpha(R)>0$,
a contradiction. Therefore $Z_\alpha>0$ throughout
$[R,T_\alpha)$, and
\eqref{eq:tail-difference} yields
\[
 Z_\alpha(r)\ge Z_\alpha(R)>0,\qquad
 Z_\alpha'(r)>0,\qquad R\le r<T_\alpha.
\]

Suppose first that $\alpha>\alpha_*$. Then
\[
 \begin{aligned}
 0<Y_\alpha(r)
 =Y_*(r)-(\alpha-\alpha_*)Z_\alpha(r)\le Y_*(r)-(\alpha-\alpha_*)Z_\alpha(R)
 <\frac12,\qquad R\le r<T_\alpha.
 \end{aligned}
\]
Since $Y_*(r)\to0$ as $r\to\infty$, we necessarily
have $T_\alpha<\infty$. By continuity and the maximality
of $T_\alpha$, it follows that $Y_\alpha(T_\alpha)=0$.
Thus $N(\alpha)\ge k+1$, and Lemma~\ref{lem:oneextra}
gives $N(\alpha)=k+1$.
Suppose next that $\alpha<\alpha_*$. Then
\[
 Y_\alpha(r)
 =Y_*(r)+(\alpha_*-\alpha)Z_\alpha(r)
 >Y_*(r)>0,\qquad R\le r<T_\alpha.
\]
If $T_\alpha=\infty$, then $N(\alpha)=k$.
Otherwise, since $Y_*(T_\alpha)>0$, we have
$Y_\alpha(T_\alpha)=1$.
As $Y_\alpha'(R)<0$ and
$Y_\alpha(T_\alpha)>Y_\alpha(R)$, the function
$Y_\alpha$ attains its minimum on $[R,T_\alpha]$
at some $d\in(R,T_\alpha)$.
At this point, $Y_\alpha'(d)=0$ and
$0<Y_\alpha(d)<1$. Hence
\[
 \E_{u(\cdot,\alpha)}(d)
 =Y_\alpha(d)^2
 \left(\frac{Y_\alpha(d)^{p-1}}{p+1}
       -\frac{d^2}{2}\right)<\left(\frac{1}{p+1}
       -\frac{d^2}{2}\right)<0,
\]
since $d^2>R^2>p>{2}/({p+1})$.
By \eqref{dissipation}, no zero can occur after $d$.
Consequently, $N(\alpha)=k$.
\end{proof}

\begin{proposition}\label{prop:fixedk}
Fix $k\ge1$. Suppose that \eqref{eq:tailsign} holds for
every $k$-node bound state. Then there exists at most one
$\alpha>0$ for which $u(\cdot,\alpha)$ is a $k$-node
bound state.
\end{proposition}

\begin{proof}
Set $S=\mathcal S_{k+1}$ and consider its boundary relative
to $(0,\infty)$. We first show that
\[
 \partial S
 =\{\alpha>0:u(\cdot,\alpha)\text{ is a $k$-node bound state}\}.
\]
Let $\alpha_*\in\partial S$. Since $S$ is open by
Lemma~\ref{lem:oneextra}, we have $\alpha_*\notin S$ and hence $N(\alpha_*)\le k$.
If $u(\cdot,\alpha_*)$ is not a bound state,
Lemma~\ref{lem:shotclassification}  implies that
$N$ is locally constant at $\alpha_*$, contradicting
$\alpha_*\in\partial S$.
Thus $u(\cdot,\alpha_*)$ is a bound state.
Choosing a sequence $\alpha_j\in S$ with
$\alpha_j\to\alpha_*$ and applying Lemma~\ref{lem:oneextra},
we obtain, for all sufficiently large $j$,
\[
 k+1\le N(\alpha_j)\le N(\alpha_*)+1\le k+1.
\]
Consequently, $N(\alpha_*)=k$.
Conversely, if $u(\cdot,\alpha_*)$ is a $k$-node bound state,
Proposition~\ref{prop:jump} gives some
$\varepsilon\in(0,\alpha_*)$ such that
\[
 (\alpha_*-\varepsilon,\alpha_*)\cap S=\varnothing,
 \qquad
 (\alpha_*,\alpha_*+\varepsilon)\subset S.
\]
In particular, $\alpha_*\in\partial S$, proving the asserted
characterization of $\partial S$.

It remains to show that $\partial S$ contains at most one
point. Suppose, to the contrary, that
$\alpha_1,\alpha_2\in\partial S$ with $\alpha_1<\alpha_2$.
By Proposition~\ref{prop:jump}, for sufficiently small
$\varepsilon>0$,
\[
 (\alpha_1,\alpha_1+\varepsilon)\subset S,
 \qquad
 (\alpha_2-\varepsilon,\alpha_2)\cap S=\varnothing.
\]
Hence
\[
 \bar\alpha:=\sup\bigl(S\cap(\alpha_1,\alpha_2)\bigr)
 \in(\alpha_1,\alpha_2).
\]
By the definition of the supremum,
$\bar\alpha\in\overline S$.
Moreover, $\bar\alpha\notin S$, since otherwise
the openness of $S$ would yield a point of
$S\cap(\alpha_1,\alpha_2)$ larger than $\bar\alpha$.
Hence $\bar\alpha\in\partial S$.
The characterization above and Proposition~\ref{prop:jump}
therefore yield $(\bar\alpha,\bar\alpha+\delta)\subset S$
for some small $\delta>0$, contradicting
the definition of $\bar\alpha$.
This proves the uniqueness of the central value.
\end{proof}

\begin{proof}[Proof of Theorem~\ref{thm:main}]
Fix an integer $k\ge1$. The existence follows from
Hadj Selem~\cite[Theorems~3.1 and~4.1]{Selem}.
Indeed, in the notation of that paper, we take
$d=n$, $2\sigma=p-1$ and $\omega=0>-(4k+n)$.
Hence \eqref{eq:PDE} admits a radial bound state $u$ with
exactly $k$ zeros in $(0,\infty)$.
The uniqueness argument at the origin in
Section~\ref{sec:prelim} excludes $u(0)=0$ for a
nontrivial solution. Changing the sign of $u$ if
necessary, we may therefore assume that $u(0)>0$.
To prove the uniqueness, it suffices by
Proposition~\ref{prop:fixedk} to verify \eqref{eq:tailsign}
for every radial $k$-node bound state with positive
central value. Let $u(\cdot,\alpha_*)$ be any such state,
and let $w$ and $v$ be the corresponding transformed
profile and shooting variation. Denote by
$c_1<\cdots<c_k$ the successive critical points of $w$.
By Lemmas~\ref{wcrit} and~\ref{E0positive}, $(-1)^i w(c_i)>\beta$ for every $1\le i\le k$.

Phase renewal holds throughout \eqref{range}.
Indeed, Proposition~\ref{prop:cubic-renewal} covers
$1<p\le3$. If  $n\ge3$ and $p>3$, then $\delta<0$,
and Proposition~\ref{lem:matched-renewal} applies.
The remaining case $n=2$ and $p>3$ follows from
Proposition~\ref{prop:fullplanar-renewal}.

We now prove by induction that
\[
 Q(c_i)>0,\qquad M(c_i)>0,\qquad T_2(c_i)>0,
 \qquad 1\le i\le k.
\]
For $i=1$, Proposition~\ref{mainfirst} and $w'(c_1)=0$ give $Q(c_1)=Q_1(c_1)>0$ and $M(c_1)>0$.
Applying phase renewal to the initial phase $(0,c_1]$
yields $T_2(c_1)>0$.
Suppose that the three inequalities hold at $c_i$
for some $1\le i<k$.  Set $\sigma_i=(-1)^i$.
Since $\sigma_iw(c_i)>\beta$,
Proposition~\ref{lem:laterphase}
applied to $(\sigma_iw,\sigma_iv)$ on $[c_i,c_{i+1}]$
gives $Q(c_{i+1})>0$ and $M(c_{i+1})>0$.
Phase renewal on the same interval yields
$T_2(c_{i+1})>0$, completing the induction.

Finally, set $\sigma=(-1)^k$.
Since $\sigma w(c_k)>\beta$ and the three sign
conditions hold at $c_k$, the terminal case of
Proposition~\ref{lem:laterphase}, applied to
$(\sigma w,\sigma v)$, yields
\[
 \sigma v(t)<0,\qquad B_0(t)>0
\]
for all sufficiently large $t$.
Lemma~\ref{lem:tailbridge} therefore gives
\eqref{eq:tailsign}.
Since the bound state was arbitrary,
Proposition~\ref{prop:fixedk} yields the uniqueness
of the central value. The uniqueness of the regular
initial value problem \eqref{uode} completes the proof.
\end{proof}

\medskip
\noindent\textbf{Conflict of interest.}
The authors declare that they have no conflicts of interest.

\medskip
\noindent\textbf{Data availability.}
Data sharing is not applicable to this article as no data were created or analyzed in this study.

\medskip
\noindent\textbf{Use of artificial intelligence.}
The authors used ChatGPT (OpenAI) for 
language editing, presentation improvements, and preliminary checks of the mathematical exposition.
The authors take full responsibility for all mathematical
content, references, and the final version of the manuscript.

\end{document}